\documentclass[reqno]{amsart}
\usepackage{amssymb}
\usepackage{graphicx}

\usepackage[usenames, dvipsnames]{color}
\usepackage{verbatim}
\usepackage{mathrsfs}
\usepackage{bm}
\usepackage{cite}
\usepackage{bbm}
\usepackage{mathtools}

\numberwithin{equation}{section}

\newtheorem{theorem}{Theorem}[section]

\newtheorem{lemma}[theorem]{Lemma}
\newtheorem{prop}[theorem]{Proposition}

\theoremstyle{definition}
\newtheorem{remark}[theorem]{Remark}

\theoremstyle{definition}

\theoremstyle{definition}

\makeatletter
\def\dashint{\operatorname%
{\,\,\text{\bf-}\kern-.98em\DOTSI\intop\ilimits@\!\!}}
\makeatother

\newcommand{\supp}{\operatorname{supp}}

\def\\det{\text{\det}}

\def\Xint#1{\mathchoice
 {\XXint\displaystyle\textstyle{#1}}%
 {\XXint\textstyle\scriptstyle{#1}}%
 {\XXint\scriptstyle\scriptscriptstyle{#1}}%
 {\XXint\scriptscriptstyle\scriptscriptstyle{#1}}%
 \!\int}
\def\XXint#1#2#3{{\setbox0=\hbox{$#1{#2#3}{\int}$}
  \vcenter{\hbox{$#2#3$}}\kern-.5\wd0}}

\def\dashint{\Xint-}

\def\.5{\frac{1}{2}}

\newcommand{\RN}[1]{%
  \textup{\uppercase\expandafter{\romannumeral#1}}%
}

\newcommand{\Div}{\operatorname{div}_H}
\newcommand{\HH}{\mathbb H}

\newcounter{marnote}

\begin{document}

\title[H\"older regularity for parabolic $p$-Laplace equations on $\mathbb{H}^{n}$]{H\"older regularity for nonhomogeneous parabolic $p$-Laplacian on the Heisenberg group}

\author[Z.W. Zhao]{Zhiwen Zhao}

\address[Z.W. Zhao]{School of Mathematics and Physics, University of Science and Technology Beijing, Beijing 100083, China.}
\email{zwzhao365@gmail.com;\,zwzhao365@163.com}

%\footnote{}

\date{\today} % delete this line to display the current date

%%% BEGIN DOCUMENT

\maketitle
%\tableofcontents
\begin{abstract}
This paper establishes local space--time H\"older estimates with explicit exponents for weak solutions to parabolic $p$-Laplace equations with gradient-dependent source terms on the Heisenberg group throughout the range $1<p<\infty$.\ The key idea is to treat the nonhomogeneous problem as a perturbation of its homogeneous counterpart.\ Our proof thus hinges on an $L^\infty$ comparison estimate between the corresponding solutions, which is obtained by combining barrier arguments with De Giorgi iteration.\ We also construct a counterexample showing that the optimal spatial and temporal H\"older exponents cannot exceed certain explicit bounds.

\end{abstract}

\maketitle
%\date{}
%\maketitle
%{\bf Abstract}

%{\bf{Keywords:}} H\"{o}lder regularity; parabolic $p$-Laplace systems; spatial Campanato estimates
%
%\noindent{\bf{MSC numbers}}: {35K92; 35B65.}

\section{Introduction}
Let $n\geq1$ be an integer.\ We identify the Heisenberg group $\HH^n$ with $\mathbb R^{2n+1}$ endowed with the group law
\begin{align*}
	x\circ y=
	\Big(x_1+y_1,...,x_{2n}+y_{2n},x_{2n+1}+y_{2n+1}
	+\frac12\sum_{i=1}^{n}(x_{i+n}y_i-x_i y_{i+n})\Big),
\end{align*}
where $x=(x_1,\ldots,x_{2n+1})$ and $y=(y_1,\ldots,y_{2n+1})$ are arbitrary elements of $\mathbb R^{2n+1}$.\ The standard left-invariant horizontal vector fields are
\begin{align*}
\begin{cases}	
	X_i=\partial_{x_i}+\frac{x_{i+n}}{2}\partial_{x_{2n+1}},&
	\text{for }i=1,\ldots,n,\\[0.5mm]
	X_i=\partial_{x_i}-\frac{x_{i-n}}{2}\partial_{x_{2n+1}},&
	\text{for }i=n+1,\ldots,2n.
\end{cases}	
\end{align*}
Write $X=\nabla_H=(X_1,\ldots,X_{2n})$ and $\Div\! F=\sum_{i=1}^{2n}X_i F_i$ for $F=(F_1,\ldots,F_{2n})$. Let $d_H$ denote the Carnot--Carath\'eodory distance induced by the horizontal metric for which these vector fields form an orthonormal frame.\ We use Lebesgue measure $dx=dx_1\cdots dx_{2n+1}$ as Haar measure on $\HH^n$. 

Suppose that $\Omega\subset\HH^n$ is a bounded domain with $C^\infty$ boundary.\ Fix $T>0$ and set $\Omega_T=\Omega\times(0,T)$.\ For $1<p<\infty$ and $P\in\mathbb R^{2n}$, define $A_p(P)=|P|^{p-2}P$ and $A_p(0)=0.$ In this paper, we consider the initial-boundary value problem as follows:
\begin{equation}\label{AQ01}
	\begin{cases}
		\partial_tu-\Div\! A_p(Xu)=b(x,t,u,Xu),&\text{in }\Omega_T,\\
		u=g(x)\;\,\text{or}\;\, A_p(Xu)\cdot\nu_H=0,
		&\text{on }\partial\Omega\times(0,T),\\
		u(x,0)=\phi(x), &\text{in }\Omega,
	\end{cases}
\end{equation}
where $g\in L^{\infty}(\partial\Omega)$, $\phi\in L^{\infty}(\Omega)$, $\nu_H$ denotes the outward horizontal unit normal to $\partial\Omega$, given by $\nu_H(x)=X\rho(x)/|X\rho(x)|$ at each point $x\in\partial\Omega$ satisfying $X\rho(x)\ne0$. Here $\rho$ is a smooth defining function for $\Omega$ such that $\Omega=\{\rho<0\}$ and $\nabla\rho\ne0$ on $\partial\Omega$. The lateral boundary conditions are alternatives. Let $b:\Omega_T\times\mathbb R\times\mathbb R^{2n}\to\mathbb R$ be a Carath\'eodory function, that is, the mapping $(x,t)\mapsto b(x,t,z,P)$ is measurable on $\Omega_T$ for every $(z,P)\in\mathbb R\times\mathbb R^{2n}$, and the mapping $(z,P)\mapsto b(x,t,z,P)$ is continuous on $\mathbb R\times\mathbb R^{2n}$ for a.e.\ $(x,t)\in\Omega_T$.\ Moreover, assume that
\begin{align} \label{AQ03}
	\begin{cases}	
		1<s,q<\infty,\quad \theta=2n+2,\quad\theta/q+p/s<p,\quad  L>0,\\[0.5mm]
		|b(x,t,u,Xu)|\leq\!\psi(x,t)+L|Xu|^{p/2},\quad 0\le\psi\in L^s((0,T);L^q(\Omega)).
	\end{cases} 
\end{align}

We call $u\in C([0,T];L^2(\Omega)) \cap L^p((0,T);HW^{1,p}(\Omega))$ a weak solution of \eqref{AQ01} if it satisfies the following integral identity
\begin{equation*}
	\int_{\Omega_{T}}\bigl(-u\partial_t\varphi+A_p(Xu)\cdot X\varphi\bigr)dxdt=\int_{\Omega_T}b(x,t,u,Xu)\varphi dxdt+\int_\Omega\phi\varphi(x,0)dx,
\end{equation*}
for all bounded test functions $\varphi\in W^{1,2}((0,T);L^2(\Omega)) \cap L^p((0,T);\mathcal{V}_p)$ vanishing near $t=T$, where
\begin{align}\label{AE13}
	\mathcal{V}_{p}=
	\begin{cases}
		HW^{1,p}_0(\Omega),&\text{for the Dirichlet case,}\\
		HW^{1,p}(\Omega),&\text{for the homogeneous Neumann case.}
	\end{cases}		
\end{align}	
Here $HW^{1,p}(\Omega)$ is the horizontal Sobolev space of functions in $L^p(\Omega)$ whose weak horizontal derivatives belong to $L^p(\Omega)$, and $HW^{1,p}_0(\Omega)$ denotes the closure of $C_0^\infty(\Omega)$ in $HW^{1,p}(\Omega)$.

For $a\in\mathbb{R}$, write $a_{+}=\max\{a,0\}.$ With $\theta,s,q$ as in \eqref{AQ03}, we define
\begin{align}\label{W01}
	\gamma=\min\left\{\frac12,\frac{p/s'-\theta/q}{p+(p-2)_+\theta/q}\right\},\quad s'=\frac{s}{s-1},
\end{align}
and
\begin{equation}\label{AQ07}
	\alpha=\frac{p\gamma}{1+p\gamma},\quad
	\beta=\frac{\gamma}{1+\gamma}=\frac{\alpha}{p-(p-1)\alpha}.
\end{equation}
Throughout the paper, unless otherwise stated, $C$ denotes a generic positive constant depending only on the prescribed data, including $n$, $p$, $q$, $s$, $T$, $\Omega$, $L$, $\|\phi\|_{L^\infty(\Omega)}$, $\|g\|_{L^\infty(\partial\Omega)}$ and $\|\psi\|_{L^{s}((-T,0);L^q(\Omega))}$.\ Its value may change from line to line.\ Let $\Subset$ stand for compact containment.

The main results of this paper are stated as follows.
\vspace{-0.5\baselineskip}
\begin{theorem}\label{thm01}
For $n\geq1$ and $1<p<\infty$, let $u$ be a weak solution of \eqref{AQ01}.\ Then we obtain that for all $x,y\in K\Subset\Omega$ and $t,\tau\in[\delta,T]\subset(0,T]$,
	\begin{equation}\label{AQ08}
		|u(x,t)-u(y,\tau)|
		\leq\! C\big(d_H(x,y)^\alpha+\min\{1,\delta\}^{-\beta}|t-\tau|^\beta\big),
	\end{equation}
	where $d_H$ is the Carnot--Carath\'eodory distance on $\HH^n$, $\alpha,\beta$ are given by \eqref{AQ07}, the constant $C$ depends solely on $\operatorname{dist}_H(K,\partial\Omega)$ and the aforementioned prescribed data.
\end{theorem}

\begin{remark}
The continuity of the mapping $(z,P)\mapsto b(x,t,z,P)$ on $\mathbb R\times\mathbb R^{2n}$ for a.e.\ $(x,t)\in\Omega_T$ is needed only for the existence proof given in Appendix~\ref{sec:exist}. For the space--time H\"older estimate in Theorem~\ref{thm01}, it suffices to assume that the mapping $(x,t)\mapsto b(x,t,u(x,t),Xu(x,t))$ is measurable on $\Omega_T$ and satisfies the growth condition in \eqref{AQ03}.
	
\end{remark}	

Set $s_\ast=1-1/s$ and define
\begin{equation}\label{AQ39}
	\alpha_0=\frac{p s_\ast-\theta/q}{1+(p-2)s_\ast},
	\quad
	\beta_0=\frac{p s_\ast-\theta/q}{p+(p-2)\theta/q}
	=\frac{\alpha_0}{p-(p-2)\alpha_0}.
\end{equation}
To construct a counterexample showing that the optimal H\"older exponents cannot in general exceed $\alpha_0$ in space and $\beta_0$ in time, it suffices to consider the following special case of \eqref{AQ01}:
\begin{equation}\label{AQ38}
	\begin{cases}
		\partial_tu-\Div\! A_p(Xu)=b(x,t,u,Xu),
		&\text{in }\Omega\times(0,1),\\
		u=0\;\,\text{or}\;\, A_p(Xu)\cdot\nu_H=0,
		&\text{on }\partial\Omega\times(0,1),\\
		u(x,0)=0, &\text{in }\Omega,
	\end{cases}
\end{equation}
where $\Omega\subset\HH^n$ is a bounded smooth domain containing the origin $0$, and
\begin{align}\label{AQ37}
\begin{cases}	
b(x,t,u,Xu)=f(x,t)+L|Xu|^{p/2},\quad L>0,\\
\psi=|f|\in L^s((0,1);L^q(\Omega)),\quad \theta/q+p/s<p,\quad 1<s,q<\infty.
\end{cases}
\end{align}

\begin{prop}\label{prop:holder-upper}
Fix $n\geq1$ and $1<p<\infty$.\ There exist $f\in L^s((0,1);L^q(\Omega))$ and a nonnegative bounded energy solution $u$ of \eqref{AQ38} under the conditions in \eqref{AQ37} such that for some $K\Subset\Omega$,
	\begin{align}\label{AQ50}
		\sup_{\substack{x,y\in K,\, x\neq y\\t\in[1/4,1]}}
		\frac{|u(x,t)-u(y,t)|}{d_H(x,y)^{\tilde{\alpha}}}
		=\infty,\quad\text{for any }\tilde{\alpha}>\alpha_0,
	\end{align}
	and
\begin{align}\label{AQ51}
		\sup_{\substack{x\in K\\t,\tau\in[1/4,1],\, t\neq\tau}}
		\frac{|u(x,t)-u(x,\tau)|}{|t-\tau|^{\tilde{\beta}}}
		=\infty,\quad\text{for any }\tilde{\beta}>\beta_0,
	\end{align}
where $\alpha_{0}$ and $\beta_{0}$ are given in \eqref{AQ39}.
\end{prop}
\begin{remark}
Observe that
\begin{align}\label{AE92}
\alpha_0-1=\frac{1-\theta/q-2/s}{1+(p-2)s_\ast},
\quad\beta_0
=\frac{p s_\ast-\theta/q}
{(p s_\ast-\theta/q)+p/s+(p-1)\theta/q}.
\end{align}
Then $\alpha_0<1$ precisely when $\theta/q+2/s>1$, whereas $\beta_0<1$ throughout the range $\theta/q+p/s<p$.\ Consequently, \eqref{AQ51} shows that temporal Lipschitz continuity cannot in general be guaranteed for any admissible pair $(q,s)$.
\end{remark}

The remainder of the paper is structured as follows.\ In Section \ref{SEC002}, we establish the global boundedness of weak solutions.\ The two key estimates underlying our approach are derived in Sections \ref{SEC003} and \ref{SEC005}, respectively.\ The former bounds the time derivative of the homogeneous solution uniformly in space, while the latter provides an $L^\infty$ comparison between the original solution and its homogeneous counterpart.\ Finally, in Section \ref{SEC006}, we use the preceding estimates to complete the proof of Theorem \ref{thm01} and construct the counterexample stated in Proposition \ref{prop:holder-upper}.\ We now conclude the introduction by first reviewing the relevant literature and then discussing the main difficulty posed by the present problem and our strategy for overcoming it.

The regularity theory of parabolic $p$-Laplace equations on the Heisenberg group $\HH^n$ is shaped by the interplay between nonlinear diffusion and the underlying sub-Riemannian geometry.\ As in the Euclidean setting, the degeneracy for $p>2$ and the singularity for $1<p<2$ come from the behavior of the diffusion coefficient $|Xu|^{p-2}$ as the horizontal gradient $Xu$ tends to zero.\ On the Heisenberg group, an additional difficulty in establishing higher regularity arises from the noncommutativity of the horizontal vector fields.\ Indeed, formally differentiating the equation along horizontal directions gives rise to commutator terms involving derivatives in the vertical direction, which are not directly controlled by the basic energy estimates.\ This prevents a straightforward adaptation of the classical Euclidean arguments for establishing spatial $C^{1,\alpha}$ regularity.\ Two principal approaches have been developed to overcome this difficulty.\ The first relies on fractional difference quotients.\ H\"ormander \cite{H1967} observed that first-order differentiability in the horizontal directions yields half-order differentiability in the commutator directions.\ Building on this observation, Capogna \cite{C1997} combined fractional difference quotient estimates with Caccioppoli-type inequalities to iteratively improve differentiability in the commutator directions, thereby establishing the local H\"older continuity of the horizontal gradients of weak solutions to quasilinear subelliptic equations with quadratic growth.\ The second is based on Riemannian approximation, whereby the underlying sub-Riemannian structure is approximated by a family of Riemannian metrics.\ The key is then to establish a priori estimates for the approximating solutions that remain uniform as the approximation parameter goes to zero.\ For applications of this approach to horizontal gradient estimates in the parabolic setting, see e.g. \cite{CCG2021,CCZ2023}.\ For further developments concerning horizontal gradient estimates and higher-order regularity on the Heisenberg group, we refer to \cite{C1997,D2004,DM200501,DM200502,MM2007,MZZ2009,R2018,MZ2021,MS2024} for elliptic equations and \cite{CCG2021,CCZ2023} for parabolic equations.\ Related results in more general sub-Riemannian settings can be found in \cite{C1999,CCLO2019,CM2022}.\ Harnack inequalities and local H\"older continuity of weak solutions have also been studied in the Heisenberg group and more general Carnot--Carath\'eodory spaces (see e.g. \cite{CDG1993,DGN1998,DZ2004,ACCN2014}), with related developments in metric measure spaces (see e.g. \cite{MS2013,H2020,H2022}).\ For an overview of the regularity theory on the Heisenberg group, we refer to \cite{CCZ2024}.

By comparison, the regularity theory for parabolic $p$-Laplace equations is more fully developed in the Euclidean setting, where both the local space--time H\"older continuity of weak solutions and their local spatial $C^{1,\alpha}$ regularity for some $\alpha\in(0,1)$ are classical results under suitable assumptions.\ For these results and further developments concerning nonlinear elliptic and parabolic equations and systems, see e.g. \cite{BDGLS2026,CM2011,CM2014,L2019,D1986,CD1988,DZ2022,DZ2024,D1983,D1993,DM2010,DM201002,DM2011,U2008,E1982,DK1992,L1994,DGV2012,DGV2008,DGV200802,AL1983,DF198501,DF198502,DF1984,C1991,BSS2022,KL2000,L2006}.\ Many of the ideas and techniques underlying the regularity theory of subelliptic equations can be traced back to the Euclidean setting.\ It is therefore instructive to briefly review the development of the Euclidean theory, with particular emphasis on the H\"older continuity of weak solutions.

Since De Giorgi introduced his truncation method for elliptic equations in \cite{D1957}, a central challenge in the regularity theory of nonlinear PDEs has been to adapt this method to establish the H\"older continuity of weak solutions to nonlinear parabolic equations of $p$-Laplace type.\ The main difficulty arises from the fact that the temporal energy is quadratic, while the spatial dissipation is of order $p$, so that the standard parabolic scaling no longer preserves the balance between them when $p\neq2$.\ A major breakthrough was achieved by DiBenedetto \cite{D1986,D1993} with the introduction of intrinsic scaling.\ The central idea is to adapt the time length of parabolic cylinders to the local oscillation of the solution, thereby restoring the balance between the temporal energy and the spatial dissipation.\ Subsequently, DiBenedetto, Gianazza and Vespri \cite{DGV2008,DGV2012} further refined this approach by introducing an exponential change of variables that allows measure estimates to propagate over sufficiently long intrinsic time intervals.\ These techniques led to H\"older regularity results for weak solutions to general degenerate quasilinear parabolic equations with gradient-dependent lower-order terms.

A new route to establishing the regularity of weak solutions of the classical parabolic $p$-Laplace equation was recently opened up by Hao, Li and Zhao \cite{HLZ202601,HLZ202602}. Their strategy consists in first establishing temporal Lipschitz regularity away from the initial time through a time-rescaling argument combined with $L^\infty$ comparison estimates and then exploiting this regularity in the implementation of intrinsic scaling.\ In particular, the resulting gain in temporal regularity enables one to overcome the difficulties in propagating spatial level-set information forward in time and establishing decay estimates for the measures of space--time level sets.\ As a consequence, they proved local H\"older continuity of weak solutions for $1<p<2$ and provided an alternative proof of the corresponding result for $p>2$.\ This approach was further developed in \cite{LZ202601}, where the time-rescaling technique was combined with De Giorgi iteration to treat singular and degenerate quasilinear parabolic equations under finite integrability assumptions on the forcing terms.\ For $p\neq2$, the dependence of the diffusion coefficient on the full gradient prevents a direct application of the scalar intrinsic scaling argument to the parabolic $p$-Laplace system.\ To circumvent this difficulty, Li and Zhao \cite{LZ202602} reduced pointwise space--time H\"older estimates to $L^2$-valued temporal H\"older estimates and time-uniform spatial Campanato estimates.\ Notably, this idea yields explicit spatial and temporal H\"older exponents.

In this paper, we aim to establish local H\"older estimates with explicit spatial and temporal exponents for weak solutions of the initial--boundary value problem in \eqref{AQ01}.\ By viewing the nonhomogeneous problem as a perturbation of its homogeneous counterpart, we reduce the proof to two key estimates.\ The first is a uniform bound on the time derivative of the homogeneous solution away from the initial time, which is obtained by combining the time-rescaling technique with an $L^\infty$ comparison estimate for $p\neq2$ and by applying Moser iteration to the time-differentiated equation for $p=2$.\ The second ingredient, which constitutes the main novelty of our approach, is an $L^\infty$ comparison estimate between the original solution and its homogeneous counterpart.\ The principal difficulty stems from the gradient dependence of the lower-order term.\ Indeed, if we apply De Giorgi iteration directly to the difference equation for the two solutions, the monotonicity of the principal part controls the difference between their transformed gradients, whereas the lower-order term involves the gradient of the original solution alone.\ To address this difficulty, we construct upper and lower barriers as suitable perturbations of the homogeneous solution.\ Comparing the original solution with these barriers allows us to absorb the gradient-dependent contribution into the diffusion term, up to a lower-order remainder controlled by Gronwall's inequality.\ Consequently, only the prescribed forcing term enters the level-set estimates, and its mixed-norm integrability suffices to close the De Giorgi iteration.

\section{Global $L^\infty$ estimates for weak solutions}\label{SEC002}

For $n\geq1$, $1<p<\infty$ and $P\in\mathbb R^{2n}$, denote
\begin{align}\label{AE100}
	V(P)=|P|^{(p-2)/2}P,\quad V(0)=0.
\end{align}
A consequence of \cite[Lemma~A.4, $(l_3)$, p.~388]{KS2023} gives the following monotonicity inequality.
\begin{lemma}\label{lem:monotonicity}
Let $n\geq1$ and $1<p<\infty$.\ Then we obtain that for all $P,Q\in\mathbb R^{2n}$,
	\begin{equation}\label{AQ09}
		\big(A_p(P)-A_p(Q)\big)\cdot(P-Q)
		\geq\! c_{p}|V(P)-V(Q)|^2,\quad c_{p}:= \frac{4(p-1)}{p^2},
	\end{equation}
where $V$ is defined by \eqref{AE100}.	
\end{lemma}

We now recall a Gagliardo--Nirenberg interpolation inequality in Heisenberg Group.
\begin{lemma}\label{lem:horizontal-gn}
Let $n\geq1$ and $1<p<\infty$.\ Choose $1<j<l<\infty$ and $0<\vartheta<1$ such that
	\begin{align*}
		\frac{1}{l}=\frac{1-\vartheta}{j}+\vartheta\left(\frac1p-\frac1{\theta}\right),\quad\theta=2n+2.
	\end{align*} 
	Then for every nonnegative $v\in HW^{1,p}(\Omega)\cap L^{j}(\Omega)$, we have 
	\begin{equation}\label{AQ10}
		\|v\|_{L^l(\Omega)}
		\le C\|Xv\|_{L^p(\Omega)}^\vartheta
		\|v\|_{L^j(\Omega)}^{1-\vartheta}
		+C\|v\|_{L^j(\Omega)},
	\end{equation}
	where $C=C(p,n,j,l,\Omega)$.\ The last term can be omitted if $v\in HW^{1,p}_0(\Omega)$.
\end{lemma}
For completeness, we include a proof here.
\begin{proof}
	\noindent{\bf Step 1.}\ We first consider functions with zero trace or functions vanishing on at least half of $\Omega$.\ On one hand, when $1<p<\theta$, in light of $1<j<l<p^\ast=p\theta/(\theta-p)$, it follows from interpolation and the horizontal Sobolev inequality that
	\begin{align*}
		\|v\|_{L^l(\Omega)}
		\leq \|v\|_{L^j(\Omega)}^{1-\vartheta}
		\|v\|_{L^{p^\ast}(\Omega)}^\vartheta
		\leq C\|v\|_{L^j(\Omega)}^{1-\vartheta}
		\|Xv\|_{L^p(\Omega)}^\vartheta .
	\end{align*}
	On the other hand, for $p\geq \theta$, we pick $1<\mu<\theta$ sufficiently close to $\theta$ such that
	\begin{align*}
		d_\mu:=1+j\left(\frac1\mu-\frac1p\right)>1,
		\quad
		\mu^\ast=\frac{\theta\mu}{\theta-\mu},
		\quad d_\mu\mu^\ast>l.
	\end{align*}
	Applying the horizontal Sobolev inequality to $v^{d_\mu}$ and using H\"older's inequality, we obtain
	\begin{align}\label{AE01}
		\|v\|_{L^{d_\mu\mu^\ast}(\Omega)}^{d_\mu}
		=\|v^{d_\mu}\|_{L^{\mu^\ast}(\Omega)}
		\leq\! C\|X(v^{d_\mu})\|_{L^\mu(\Omega)}
		\leq\! Cd_\mu\|v\|_{L^j(\Omega)}^{d_\mu-1}
		\|Xv\|_{L^p(\Omega)}.
	\end{align}
	Observe that
	\begin{align*}
		\frac1l
		&=\frac{1-\vartheta}{j}
		+\vartheta\left(\frac1p-\frac1\theta\right)
		=\frac{1-\vartheta}{j}
		+\vartheta\left(\frac1{\mu^\ast}
		-\frac{d_\mu-1}{j}\right)
		=\frac{1-d_\mu\vartheta}{j}
		+\frac{d_\mu\vartheta}{d_\mu\mu^\ast}.
	\end{align*}
	Since $j<l<d_\mu\mu^\ast$, we have $0<d_\mu\vartheta<1$. Thus, by interpolation, we have from \eqref{AE01} that
	\begin{align}\label{AE02}
		\|v\|_{L^l(\Omega)}
		\leq\! \|v\|_{L^j(\Omega)}^{1-d_\mu\vartheta}
		\|v\|_{L^{d_\mu\mu^\ast}(\Omega)}^{d_\mu\vartheta}
		\leq\! C\|v\|_{L^j(\Omega)}^{1-\vartheta}
		\|Xv\|_{L^p(\Omega)}^\vartheta.
	\end{align}
	This gives \eqref{AQ10} without the last term.
	
	\noindent{\bf Step 2.}\ We now consider the general case.\ Without loss of generality, assume that $v\not\equiv0$. Denote
	\begin{align*}
		k=(2/|\Omega|)^{1/j}\|v\|_{L^j(\Omega)}.
	\end{align*}
	By Chebyshev's inequality, we have
	\begin{align*}
		|\{v>k\}|\leq \frac{1}{k^j}\int_\Omega v^j dx=\frac{|\Omega|}{2},
	\end{align*}
	which implies that
	\begin{align*}
		|\{(v-k)_+=0\}|\geq\!|\Omega|/2.
	\end{align*}
	Then applying \eqref{AE02} to $(v-k)_+$, we deduce
	\begin{align*}
		&\|v\|_{L^l(\Omega)}
		\leq\! \|(v-k)_+\|_{L^l(\Omega)}
		+k|\Omega|^{1/l}\notag\\
		&\leq\! C\|Xv\|_{L^p(\Omega)}^\vartheta
		\|v\|_{L^j(\Omega)}^{1-\vartheta}
		+2^{1/j}|\Omega|^{1/l-1/j}
		\|v\|_{L^j(\Omega)}.
	\end{align*}
	This proves \eqref{AQ10}.
\end{proof}

\begin{lemma}[Embedding of the energy space]\label{lem06}
Fix $n\geq1$, $1<p<\infty$.\ For $1<q,s\leq\infty$ and $\theta=2n+2$, let $\theta/q+p/s<p$.\ Then we have
	\begin{equation}\label{AQ06}
		L^\infty((0,T);L^2(\Omega))
		\cap L^p((0,T);\mathcal V_p)
		\hookrightarrow L^{s'}((0,T);L^{q'}(\Omega)),
	\end{equation}
where $q'=q/(q-1)$, $s'=s/(s-1)$, $\mathcal V_p$ is defined by \eqref{AE13}.\ More precisely, every function $v$ in the space on the left satisfies
	\begin{align}\label{eq:energy-embedding-bound}
		\|v\|_{L^{s'}((0,T);L^{q'}(\Omega))}\leq\!C\big(T^{1/s'-1/p}\|Xv\|_{L^p(\Omega_T)}+T^{1/s'}\|v\|_{L^\infty((0,T);L^2(\Omega))}\big),
	\end{align}
	where $C=C(p,n,q,\Omega)$.
\end{lemma}

\begin{proof}
Let $v\in L^\infty((0,T);L^2(\Omega))\cap L^p((0,T);\mathcal V_p)$. If $q\geq2$, then $q'\leq2$. It follows from H\"older's inequality that
	\begin{align*}
	\|v\|_{L^{s'}((0,T);L^{q'}(\Omega))}\leq\! T^{1/s'}|\Omega|^{1/q'-1/2}
	\|v\|_{L^\infty((0,T);L^2(\Omega))}.
	\end{align*}
If $1<q<2$, we have $1<q<\theta$.\ The exponent assumption in Lemma \ref{lem06} gives that
\begin{align*}
\frac1p<\frac q\theta,
\quad
\frac1{s'}=1-\frac1s>\frac{\theta}{pq}.
\end{align*}
Consequently, we deduce
\begin{align*}
\left(\frac12+\frac1\theta-\frac1p\right)
	-\left(\frac1q-\frac12\right)>(q-1)\left(\frac1q-\frac1\theta\right)>0,
\end{align*}
and hence
\begin{align*}
0<\frac1q-\frac12
<\frac12+\frac1\theta-\frac1p,
\quad
s'<\frac{pq}{\theta}<p.
\end{align*}
Set
\begin{align*}
	\vartheta=\frac{\frac1q-\frac12}{\frac12+\frac1\theta-\frac1p}\in(0,1).
\end{align*}
Then we obtain
\begin{align*}
\frac1{q'}=\frac{1-\vartheta}{2}+\vartheta\left(\frac1p-\frac1\theta\right).
\end{align*}
Applying Lemma~\ref{lem:horizontal-gn} with $j=2$ and $l=q'$, followed by Young's inequality, we obtain that for almost every $t\in(0,T)$,
	\begin{align*}
		\|v(\cdot,t)\|_{L^{q'}(\Omega)}
		&\leq\!
		C\|Xv(\cdot,t)\|_{L^p(\Omega)}^\vartheta
		\|v(\cdot,t)\|_{L^2(\Omega)}^{1-\vartheta}
		+C\|v(\cdot,t)\|_{L^2(\Omega)}\\
		&\leq\!
		C\left(
		\|Xv(\cdot,t)\|_{L^p(\Omega)}
		+\|v(\cdot,t)\|_{L^2(\Omega)}
		\right).
	\end{align*}
Since $s'<p$, we have from H\"older's inequality that
	\begin{align*}
		\|v\|_{L^{s'}((0,T);L^{q'}(\Omega))}
		&\leq\!
		C\big(
		\|Xv\|_{L^{s'}((0,T);L^p(\Omega))}
		+\|v\|_{L^{s'}((0,T);L^2(\Omega))}
		\big)\\
		&\leq\!
		C\big(
		T^{1/s'-1/p}\|Xv\|_{L^p(\Omega_T)}
		+T^{1/s'}\|v\|_{L^\infty((0,T);L^2(\Omega))}
		\big).
	\end{align*}
	This proves \eqref{eq:energy-embedding-bound} and thus \eqref{AQ06}.
\end{proof}

Define
\begin{align}\label{AE10}
	\mathcal{Q}_1=
	\begin{cases}
		\|\phi\|_{L^\infty(\Omega)}, &\text{for the homogeneous Neumann case},\\
		\max\{\|\phi\|_{L^\infty(\Omega)},\|g\|_{L^\infty(\Omega)}\},&\text{for the Dirichlet case},
	\end{cases}
\end{align}
and 
\begin{align}\label{AE05}
	\mathcal{Q}_2=\|\psi\|_{L^s((0,T);L^q(\Omega))},\quad \kappa=\frac1{q'}+\frac{p}{\theta s'},\quad
	\sigma=\kappa+\frac{p-2}{s'},
\end{align}
where $s'=s/(s-1)$ and $q'=q/(q-1)$. By \eqref{AQ03}, we have
\begin{align*}
	\kappa-1=\frac{p}{\theta s'}-\frac1q>0.
\end{align*}
This shows that
\begin{align*}
	\sigma=\kappa+\frac{p-2}{s'}
	=(\kappa-1)+\frac1s+\frac{p-1}{s'}>0.
\end{align*}
We are now ready to establish the global $L^\infty$ bound.
\begin{theorem}\label{lem:global-bound}
	For $n\geq1$ and $1<p<\infty$, every energy solution of \eqref{AQ01} satisfies
	\begin{equation}\label{AQ11}
		\|u\|_{L^\infty(\Omega_T)}
		\leq\! \mathcal{Q}_1+C\big(\mathcal{Q}_2+\mathcal{Q}_2^{\kappa/\sigma}\big),
		\quad C=C(p,n,q,s,L,\Omega,T),
	\end{equation}
	where $\mathcal{Q}_{1},\mathcal{Q}_{2},\kappa,\sigma$ are defined by \eqref{AE10}--\eqref{AE05}.
\end{theorem}

\begin{proof}
	\noindent{\bf Step 1.}\ We first assume that $u$ is bounded.\ Let $k\ge \mathcal{Q}_1$, $w=(u-k)_+$, and $m\geq2$.\ Testing \eqref{AQ01} with $w^{m-1}$, it follows from the Steklov averaging that for $t\in(0,T)$,
	\begin{align*}
		\frac1m\frac d{dt}\int_\Omega w^m dx+(m-1)\int_\Omega w^{m-2}|Xw|^pdx
		\leq \int_\Omega\big(\psi+L|Xw|^{p/2}\big)w^{m-1}dx,
	\end{align*}
	which, combined with Young's inequality, leads to that
	\begin{align}\label{AE03}
		&\frac{d}{dt}\int_\Omega w^mdx
		-\frac{mL^2}{2(m-1)}\int_\Omega w^mdx+\frac{m(m-1)}{2}
		\int_\Omega w^{m-2}|Xw|^pdx\notag\\
		&\leq\! m\int_\Omega\psi w^{m-1}dx.
	\end{align}
	Write $\gamma_m=mL^2/(2(m-1))$. Multiplying \eqref{AE03} by $e^{-\gamma_{m}t}$, we obtain
	\begin{align*}
		\frac{d}{dt}
		\left(e^{-\gamma_m t}\int_\Omega w^mdx\right)
		+\frac{m(m-1)}{2}e^{-\gamma_m t}
		\int_\Omega w^{m-2}|Xw|^pdx\leq me^{-\gamma_m t}
		\int_\Omega\psi w^{m-1} dx.
	\end{align*}
Here and below, $e$ denotes the base of the natural logarithm.\ Since $k\ge\mathcal Q_1$, we have $w(\cdot,0)=(\phi-k)_+=0$.\ Set $b_m=m+p-2$.\ Integrating over $(0,\tau)$ with any $\tau\in(0,T)$, we deduce
	\begin{align*}
		&\int_\Omega w(x,\tau)^mdx+\frac{m(m-1)}{2}\Big(\frac p{b_m}\Big)^p\int_0^\tau\!\int_\Omega|X(w^{b_m/p})|^pdxdt\notag\\
		&\leq\! me^{\gamma_m T}\int_{\Omega_T}\psi w^{m-1}dxdt,
	\end{align*}
	which implies that
	\begin{equation}\label{AQ13}
		E_k:=\operatorname*{ess\,sup}_{0<t<T}
		\int_\Omega w^m\,dx
		+\int_{\Omega_T}|X(w^{b_m/p})|^p\,dxdt
		\le C\int_{\Omega_T}\psi w^{m-1}\,dxdt,
	\end{equation}
	where $C=C(p,m,L,T)$. Testing \eqref{AQ01} with $-(-u-k)_+^{m-1}$ yields the same estimate for $(-u-k)_+$.
	
	Since $\kappa>1$, we choose $m\ge2$ sufficiently large such that
	\begin{align*}
		\ell:=m\kappa+\frac{p-2}{s'}>m,
	\end{align*}
	where $\kappa$ is defined by \eqref{AE05}. Applying Lemma \ref{lem:horizontal-gn} to $w^{b_m/p}$ with
	\begin{align*}
		j=\frac{pm}{b_m},\quad
		l=\frac{pq'\ell}{b_m},\quad
		\vartheta=\frac{b_m}{s'\ell},
	\end{align*}
	we have
	\begin{align}\label{AE06}
		\|w^{b_m/p}\|_{L^l(\Omega)}\leq C\|X(w^{b_m/p})\|_{L^p(\Omega)}^\vartheta
		\|w^{b_m/p}\|_{L^j(\Omega)}^{1-\vartheta}+C\|w^{b_m/p}\|_{L^j(\Omega)}.
	\end{align}
	Indeed, since
	\begin{align*}
		pm-b_m=(p-1)(m-1)+1>0,\quad
		s'\ell-b_m=m(s'\kappa-1)>0,
	\end{align*}
	we have $1<j<l$ and $0<\vartheta<1$. Moreover, we have
	\begin{align*}
		\frac{1-\vartheta}{j}
		+\vartheta\left(\frac1p-\frac1\theta\right)
		&=\!\frac{b_m}{p\ell}
		\bigg(\frac{\ell-b_m/s'}{m}
		+\frac1{s'}\left(1-\frac p\theta\right)\bigg)\notag\\
		&=\!\frac{b_m}{p\ell}
		\left(\kappa-\frac{p}{\theta s'}\right)
		=\frac{b_m}{pq'\ell}
		=\frac1l.
	\end{align*}
	Raising the resulting interpolation inequality in \eqref{AE06} to the power $p\ell/b_m$ and using the fact that
	\begin{align*}
		\frac{\ell\vartheta}{b_m}=\frac1{s'},
		\quad
		\frac{\ell(1-\vartheta)}{m}
		=\kappa-\frac1{s'},
	\end{align*}
	we obtain that for $t\in(0,T)$,
	\begin{align*}
		\|w(\cdot,t)\|_{L^{q'\ell}(\Omega)}^\ell
		&\leq\! C
		\left(\int_\Omega|X(w^{b_m/p})|^p\,dx\right)^{\frac{1}{s'}}
		\left(\int_\Omega w^mdx\right)^{\kappa-\frac{1}{s'}}+C\left(\int_\Omega w^mdx\right)^{\frac{\ell}{m}}.
	\end{align*}
	This, together with the definition of $E_k$ in \eqref{AQ13}, shows that
	\begin{align*}
		\|w\|_{L^{s'\ell}((0,T);L^{q'\ell}(\Omega))}^\ell\leq& C E_k^{\kappa-1/s'}\left(\int_{\Omega_T}|X(w^{b_m/p})|^p\,dxdt\right)^{1/s'}+CT^{1/s'}E_k^{\ell/m}\\
		\leq& C\big(E_k^\kappa+T^{1/s'}E_k^{\ell/m}\big),
	\end{align*}
	which gives that
	\begin{align*}
		\|w\|_{L^{s'\ell}((0,T);L^{q'\ell}(\Omega))}\leq\! C\big(E_k^{\kappa/\ell}+E_k^{1/m}\big).
	\end{align*}
	
	For $k\ge \mathcal{Q}_1$, define
	\begin{align*}
		Y(k)=\|\mathbf1_{\{u>k\}}\|_{L^{s'}((0,T);L^{q'}(\Omega))},
		\quad
		\mu_0=1-\frac{m-1}{\ell},
	\end{align*}
	where $\mathbf{1}_{\{u>k\}}$ denotes the characteristic function of the superlevel set $\{u>k\}$. Note that
	\begin{align*}
		\frac1s+\frac{m-1}{s'\ell}+\frac{\mu_0}{s'}=1,
		\quad
		\frac1q+\frac{m-1}{q'\ell}+\frac{\mu_0}{q'}=1.
	\end{align*}
Then we infer from \eqref{AQ13} and H\"older's inequality that
	\begin{align*}
		E_k\leq\! C\int_{\Omega_T}
		\psi w^{m-1}\mathbf1_{\{u>k\}}dxdt\leq\! C\mathcal Q_2\|w\|_{L^{s'\ell}((0,T);L^{q'\ell}(\Omega))}^{m-1}
		Y(k)^{\mu_0},
	\end{align*}
	where $\mathcal{Q}_{2}$ is given in \eqref{AE05}.\ Combining the preceding two estimates, we obtain
	\begin{align*}
		\|w\|_{L^{s'\ell}((0,T);L^{q'\ell}(\Omega))}&\leq\! C\big(\mathcal Q_2Y(k)^{\mu_0}\big)^{\kappa/\ell}
		\|w\|_{L^{s'\ell}((0,T);L^{q'\ell}(\Omega))}^{(m-1)\kappa/\ell}\notag\\
		&\quad+C\big(\mathcal Q_2Y(k)^{\mu_0}\big)^{1/m}
		\|w\|_{L^{s'\ell}((0,T);L^{q'\ell}(\Omega))}^{(m-1)/m}.
	\end{align*}
Observe that
	\begin{align*}
		1-\frac{(m-1)\kappa}{\ell}
		=\frac{\kappa+(p-2)/s'}{\ell}
		=\frac{\sigma}{\ell}>0,
		\quad
		1-\frac{m-1}{m}=\frac1m>0,
	\end{align*}
	where $\sigma$ is defined in \eqref{AE05}. It then follows from Young's inequality that
	\begin{equation}\label{AQ15}
		\|w\|_{L^{s'\ell}((0,T);L^{q'\ell}(\Omega))}
		\leq\! C\big(
		\big(\mathcal Q_2Y(k)^{\mu_0}\big)^{\kappa/\sigma}
		+\mathcal Q_2Y(k)^{\mu_0}
		\big).
	\end{equation}
	For $h>k\ge\mathcal Q_1$, we have
	\begin{align}\label{AE07}
		(h-k)^\ell Y(h)\leq\!\|w^\ell\|_{L^{s'}((0,T);L^{q'}(\Omega))}=\|w\|_{L^{s'\ell}((0,T);L^{q'\ell}(\Omega))}^\ell.
	\end{align}
Since
	\begin{align*}
		\frac{\mu_0\ell\kappa}{\sigma}=\frac{(\ell-m+1)\kappa}{\sigma}
		=1+\frac{\ell(\kappa-1)}{\sigma}>1,\quad
		\mu_0\ell=1+\ell-m>1,
	\end{align*}
we deduce from \eqref{AQ15}--\eqref{AE07} that
	\begin{align}\label{AQ16}
		(h-k)^\ell Y(h)
		&\leq\! C\mathcal Q_2^{\kappa\ell/\sigma}
		Y(k)^{1+\ell(\kappa-1)/\sigma}
		+C\mathcal Q_2^\ell Y(k)^{1+\ell-m}\notag\\
		&\leq\! \overline{C}\big(\mathcal Q_2+\mathcal Q_2^{\kappa/\sigma}\big)^\ell
		Y(k)^{1+\epsilon},
	\end{align}
	where
	\begin{align*}
		\epsilon:=\min\Big\{
		\frac{\ell(\kappa-1)}{\sigma},\,\ell-m
		\Big\}>0,
	\end{align*}
	and in the last inequality we also used the fact that $Y(k)\leq T^{1/s'}|\Omega|^{1/q'}$. The role of the high power in the truncation test is now apparent.\ In the singular range $1<p<2$, the choice $m=2$ does not necessarily guarantee that
	\begin{align*}
	\ell-m=m(\kappa-1)+\frac{p-2}{s'}>0.
	\end{align*}
By picking $m$ sufficiently large, we ensure that the right-hand side of \eqref{AQ16} is superlinear in $Y(k)$, thereby allowing the level-set iteration to close in the following.
	
If $\mathcal Q_2=0$, \eqref{AQ13} gives $w=0$ a.e. in $\Omega_T$. Otherwise, define
	\begin{align*}
		k_i=\mathcal Q_1+k_*(1-2^{-i}),
		\quad i\geq0,
	\end{align*}
	where
	\begin{align*}
		k_*:=2^{1+1/\epsilon}\overline{C}^{1/\ell}
		\big(\mathcal Q_2+\mathcal Q_2^{\kappa/\sigma}\big)
		\big(T^{1/s'}|\Omega|^{1/q'}\big)^{\epsilon/\ell},
	\end{align*}
	with $\overline{C}$ as in \eqref{AQ16}. Since $k_{i+1}-k_i=2^{-i-1}k_*$, we obtain from \eqref{AQ16} that
	\begin{align*}
		Y(k_{i+1})
		\leq\! \frac{\overline{C}2^{(i+1)\ell}}{k_*^\ell}
		\big(\mathcal Q_2+\mathcal Q_2^{\kappa/\sigma}\big)^\ell
		Y(k_i)^{1+\epsilon}=\!2^{i\ell-\ell/\epsilon}
		\big(T^{1/s'}|\Omega|^{1/q'}\big)^{-\epsilon}
		Y(k_i)^{1+\epsilon}.
	\end{align*}
	Claim that
	\begin{align*}
		Y(k_i)\leq\! Y(\mathcal Q_1)2^{-i\ell/\epsilon},\quad\text{for all }i\geq0.
	\end{align*}
	The assertion is immediate for $i=0$ since $k_0=\mathcal Q_1$.\ Assuming that it holds for some $i\ge0$, we obtain
	\begin{align*}
		Y(k_{i+1})
		&\leq\! 2^{i\ell-\ell/\epsilon}
		\big(T^{1/s'}|\Omega|^{1/q'}\big)^{-\epsilon}
		Y(k_i)^{1+\epsilon}\\
		&\leq\! Y(\mathcal Q_1)
		\bigg(\frac{Y(\mathcal Q_1)}
		{T^{1/s'}|\Omega|^{1/q'}}\bigg)^\epsilon
		2^{-(i+1)\ell/\epsilon}\leq\! Y(\mathcal Q_1)2^{-(i+1)\ell/\epsilon},
	\end{align*}
	which completes the induction. Then we have
	\begin{align*}
		0\leq\! Y(\mathcal Q_1+k_*)
		\leq\! Y(k_i)
		\leq\! Y(\mathcal Q_1)2^{-i\ell/\epsilon}
		\longrightarrow0,
		\quad\text{as }i\to\infty.
	\end{align*}
This implies that
	\begin{align*}
		u\leq\!\mathcal Q_1+k_*,\quad\text{a.e. in }\Omega_T.
	\end{align*}
	Applying the same argument to $(-u-k)_+$, we obtain
	\begin{align*}
		-u\leq\!\mathcal Q_1+k_*,
		\quad\text{a.e. in }\Omega_T.
	\end{align*}
	This proves \eqref{AQ11}, with a constant independent of the provisional bound on $u$.
	
	\noindent{\bf Step 2.}\ We now remove the boundedness assumption on $u$ made in Step 1 by constructing a sequence of bounded approximations. Fix an arbitrary energy solution $u$ of \eqref{AQ01}--\eqref{AQ03}. For simplicity, denote
	\begin{align*}
		F(x,t)=b(x,t,u(x,t),Xu(x,t)).
	\end{align*}
	For $a\ge0$ and $z\in\mathbb R$, write
	\begin{align*}
		T_a(z)=\max\{-a,\min\{a,z\}\}.
	\end{align*}
	Define $f(x,t)=T_{\psi(x,t)}(F(x,t))$. By \eqref{AQ03}, we know
	\begin{align*}
		|f|\leq\!\psi,\quad |F-f|=\!(|F|-\psi)_+\leq\! L|Xu|^{p/2}=\!L|V(Xu)|.
	\end{align*}
	Define
	\begin{align}\label{AE82}
		d_{\ast}=
		\begin{cases}
			\displaystyle\frac{F-f}{|V(Xu)|},&\text{if } |Xu|>0,\\[3pt]
			0,&\text{if } |Xu|=0.
		\end{cases}
	\end{align}
	Then we obtain
	\begin{align*}
		F=f+d_{\ast}|V(Xu)|,\quad
		|f|\leq\psi,\quad |d_{\ast}|\leq\! L,
		\quad\text{in }\Omega_T.
	\end{align*}
	For each $N\in\mathbb N$, we consider the following auxiliary problem
	\begin{align*}
		\begin{cases}
			\displaystyle
			\partial_tu_N-\Div\! A_p(Xu_N)
			=T_N(f)+d_{\ast}\min\{|V(Xu_N)|,N\},
			&\text{in }\Omega_T,\\[1pt]
			u_N=g\;\,\text{or}\;\, A_p(Xu_N)\cdot\nu_H=0,
			&\text{on }\partial\Omega\times(0,T),\\[1pt]
			u_N(\cdot,0)=\phi,
			&\text{in }\Omega.
		\end{cases}
	\end{align*}
	The right-hand side is bounded for each fixed $N$. Indeed, we have
	\begin{align*}
		\big|T_N(f)+d_{\ast}\min\{|V(Xu_N)|,N\}\big|\leq\!\min\!\big\{(1+L)N,\psi+L|Xu_N|^{p/2}\big\}.
	\end{align*}
	To construct $u_N$, define
	\begin{align*}
		\mathcal K_N=
		\{G\in L^2(\Omega_T):|G|\leq LN
		\text{ a.e. in }\Omega_T\}.
	\end{align*}
	For $\widetilde{\gamma}>0$, equip $\mathcal K_N$ with the metric
	induced by the weighted norm
	\begin{align*}
		\|G\|_{\widetilde{\gamma}}:=
		\left(\int_{\Omega_T}e^{-\widetilde{\gamma} t}|G|^2\,dxdt\right)^{1/2}.
	\end{align*}
	Since
	\begin{align*}
		e^{-\widetilde{\gamma} T/2}\|G\|_{L^2(\Omega_T)}
		\le\|G\|_{\widetilde{\gamma}}
		\le\|G\|_{L^2(\Omega_T)},
	\end{align*}
	then $\mathcal K_N$ is complete with respect to this metric. For each $G\in\mathcal K_N$, let $u[G]$ be the unique
	energy solution of
	\begin{equation*}
		\begin{cases}
			\partial_tu[G]-\Div\! A_p(Xu[G])=T_N(f)+G,
			&\text{in }\Omega_T,\\
			u[G]=g\ \text{or}\ A_p(Xu[G])\cdot\nu_H=0,
			&\text{on }\partial\Omega\times(0,T),\\
			u[G](\cdot,0)=\phi,
			&\text{in }\Omega,
		\end{cases}
	\end{equation*}
	whose existence and uniqueness follow from Step 1 in the proof of existence of weak solutions to problem \eqref{AQ01}, given in Appendix \ref{sec:exist}. For $G\in \mathcal K_N$, define
	\begin{align*}
		\mathcal S_N(G)=
		d_{\ast}\min\{|V(Xu[G])|,N\}.
	\end{align*}
	Clearly, $\mathcal S_N$ maps $\mathcal K_N$ into itself. 
	
	For $G_1,G_2\in\mathcal K_N$, set $z=u[G_1]-u[G_2]$.\ Testing the difference equation with $e^{-\widetilde{\gamma} t}z$ via Steklov averaging, it follows from \eqref{AQ09} that
	\begin{align*}
		&\frac12e^{-\widetilde{\gamma} T}\|z(\cdot,T)\|_{L^2(\Omega)}^2
		+\frac{\widetilde{\gamma}}{2}\int_{\Omega_T}
		e^{-\widetilde{\gamma} t}|z|^2dxdt\notag\\
		&\quad+c_p\int_{\Omega_T}e^{-\widetilde{\gamma} t}
		|V(Xu[G_1])-V(Xu[G_2])|^2dxdt\\
		&\le\int_{\Omega_T}e^{-\widetilde{\gamma} t}(G_1-G_2)zdxdt\le\frac{\widetilde{\gamma}}{2}\int_{\Omega_T}
		e^{-\widetilde{\gamma} t}|z|^2dxdt
		+\frac{1}{2\widetilde{\gamma}}\int_{\Omega_T}
		e^{-\widetilde{\gamma} t}|G_1-G_2|^2dxdt,
	\end{align*}
	where $c_p=4(p-1)/p^2$. Consequently, we have
	\begin{align}\label{AE09}
		\int_{\Omega_T}e^{-\widetilde{\gamma} t}|V(Xu[G_1])-V(Xu[G_2])|^2dxdt\le\frac{1}{2c_p\widetilde{\gamma}}
		\int_{\Omega_T}e^{-\widetilde{\gamma} t}|G_1-G_2|^2dxdt.
	\end{align}
In light of the fact that
	\begin{align*}
		&|\mathcal{S}_N(G_1)-\mathcal{S}_N(G_2)|\leq\! L\left|\min\{|V(Xu[G_1])|,N\}
		-\min\{|V(Xu[G_2])|,N\}\right|\\
		&\leq\! L\big||V(Xu[G_1])|-|V(Xu[G_2])|\big|\leq\! L|V(Xu[G_1])-V(Xu[G_2])|,
	\end{align*}
	we deduce from \eqref{AE09} that
	\begin{align*}
		\|\mathcal S_N(G_1)-\mathcal S_N(G_2)\|_{\widetilde{\gamma}}
		\leq\frac{L}{\sqrt{2c_p\widetilde{\gamma}}}
		\|G_1-G_2\|_{\widetilde{\gamma}}.
	\end{align*}
	Choosing $\widetilde{\gamma}>L^2/(2c_p)$, we conclude that $\mathcal S_N$ is a contraction on $\mathcal K_N$.\ By the Banach fixed point theorem, there exists a unique $G_N\in\mathcal K_N$ such that $G_N=\mathcal S_N(G_N)$. Thus $u_N:=u[G_N]$ solves the above auxiliary problem.
	
	To establish the boundedness of $u_N$, define
	\begin{align*}
		\bar u_N(t)=\mathcal Q_1+(1+L)Nt,\quad t\in[0,T],
	\end{align*}
	where $\mathcal{Q}_{1}$ is defined by \eqref{AE10}.\ Note that
	\begin{align*}
		|T_N(f)+d_{\ast}\min\{|V(Xu_N)|,N\}|
		\leq\!(1+L)N=\partial_t\bar u_N.
	\end{align*}
	Then testing the equations for $\pm u_N$ with $(\pm u_N-\bar u_N)_+$, respectively, we have from Steklov averaging that for $t\in(0,T),$
	\begin{align*}
		\frac12\int_\Omega(\pm u_N(x,t)-\bar u_N(t))_+^2dx+\int_0^t\!\int_\Omega|X(\pm u_N-\bar u_N)_+|^pdxds\leq0.
	\end{align*}
	Hence we obtain
	\begin{align*}
		\|u_N\|_{L^\infty(\Omega_T)}
		\leq\!\mathcal Q_1+(1+L)NT<\!\infty.
	\end{align*}
	Observe that
	\begin{align*}
		|T_N(f)+d_{\ast}\min\{|V(Xu_N)|,N\}|
		\leq\!\psi+L|Xu_N|^{p/2},
	\end{align*}
	where $d_{\ast}$ is defined by \eqref{AE82}. Therefore, applying Step 1 above to $u_N$, we obtain
	\begin{align}\label{AE12}
		\|u_N\|_{L^\infty(\Omega_T)}
		\le\!\mathcal Q_1+
		C\big(\mathcal Q_2+\mathcal Q_2^{\kappa/\sigma}\big),
	\end{align}
	with $C$ independent of $N$.
	
	We now show that the bounded approximations $u_N$ converge to the given energy solution $u$.\ By \eqref{AQ06}, $|f|\le\psi$ and H\"older's inequality, we have
	\begin{align*}
		&\int_{\Omega_T}|f|(1+|u|)dxdt\leq\int_0^T\|\psi(\cdot,t)\|_{L^q(\Omega)}\|1+|u(\cdot,t)|\|_{L^{q'}(\Omega)}dt\\
		&\leq\!\|\psi\|_{L^s((0,T);L^q(\Omega))}
		\|1+|u|\|_{L^{s'}((0,T);L^{q'}(\Omega))}\notag\\
		&\leq\!\mathcal Q_2\big(
		T^{1/s'}|\Omega|^{1/q'}
		+\|u\|_{L^{s'}((0,T);L^{q'}(\Omega))}
		\big)<\infty.
	\end{align*}
	Let $z_N=u_N-u$. From \eqref{AE12}, we have
	\begin{align*}
		|z_N|\leq\! |u_N|+|u|\le\! \mathcal Q_1+C\bigl(\mathcal Q_2+\mathcal Q_2^{\kappa/\sigma}\bigr)+|u|\leq\! C(1+|u|),
	\end{align*}
	with $C$ independent of $N$. This implies that
	\begin{align*}
		|T_N(f)-f||z_N|\leq\! C|f|(1+|u|)\in L^1(\Omega_T).
	\end{align*}
	Subtracting the equations for $u_N$ and $u$, we obtain
	\begin{align}\label{AE15}
		&\partial_tz_N-\Div\bigl(A_p(Xu_N)-A_p(Xu)\bigr)\notag\\
		&=T_N(f)-f
		+d_{\ast}\bigl(\min\{|V(Xu_N)|,N\}-|V(Xu)|\bigr),
		\quad\text{in }\Omega_T,
	\end{align}
	and
	\begin{align*}
		z_N\!\in\! C([0,T];L^2(\Omega))
		\cap L^p((0,T);\mathcal{V}_{p}),\quad 	z_N(\cdot,0)=0\quad\text{in }\Omega,
	\end{align*}
	where $\mathcal{V}_{p}$ is defined by \eqref{AE13}.\ Testing \eqref{AE15} with $z_N$, we obtain from Steklov averaging that for every $t\in[0,T]$,
	\begin{align*}
		&\frac12\|z_N(\cdot,t)\|_{L^2(\Omega)}^2+\int_{\Omega\times(0,t)}\bigl(A_p(Xu_N)-A_p(Xu)\bigr)\cdot(Xu_N-Xu)dxd\tau\\
		&=\int_{\Omega\times(0,t)}
		d_{\ast}\bigl(\min\{|V(Xu_N)|,N\}-|V(Xu)|\bigr)z_Ndxd\tau\notag\\
		&\quad +\int_{\Omega\times(0,t)}(T_N(f)-f)z_Ndxd\tau.
	\end{align*}
	From the triangle inequality, we have
	\begin{align*}
		&\big|\min\{|V(Xu_N)|,N\}-|V(Xu)|\big|\\
		&\leq\!\big|\min\{|V(Xu_N)|,N\}-\min\{|V(Xu)|,N\}\big|+\big|\min\{|V(Xu)|,N\}-|V(Xu)|\big|\\
		&\leq\!\big||V(Xu_N)|-|V(Xu)|\big|+(|V(Xu)|-N)_+\notag\\
		&\leq\! |V(Xu_N)-V(Xu)|+(|V(Xu)|-N)_+.
	\end{align*}
	This, in combination with $|d_{\ast}|\leq L$ and Young's inequality, reads that
	\begin{align*}
		&\big|d_{\ast}\bigl(\min\{|V(Xu_N)|,N\}
		-|V(Xu)|\bigr)z_N\big|\\
		&\leq\! L|V(Xu_N)-V(Xu)||z_N|+L(|V(Xu)|-N)_+|z_N|\\
		&\leq\!\frac{c_p}{2}|V(Xu_N)-V(Xu)|^2
		+\frac{L^2(1+c_p)}{2c_p}|z_N|^2
		+\frac12(|V(Xu)|-N)_+^2,
	\end{align*}
where $c_{p}$ is given by \eqref{AQ09}.\ Combining this and \eqref{AQ09}, we obtain that for $t\in[0,T],$
	\begin{align}\label{AE16}
		&\|z_N(\cdot,t)\|_{L^2(\Omega)}^2
		+c_p\int_{\Omega\times(0,t)}
		|V(Xu_N)-V(Xu)|^2dxd\tau\notag\\
		&\leq\!\frac{L^2(1+c_p)}{c_p}
		\int_0^t\|z_N(\cdot,\tau)\|_{L^2(\Omega)}^2d\tau+C\int_{\Omega_T}|T_N(f)-f|(1+|u|)dxdt\notag\\
		&\quad+\int_{\Omega_T}(|V(Xu)|-N)_+^2dxdt.
	\end{align}
Since
	\begin{align*}
		\begin{cases}	
			|T_N(f)-f|(1+|u|)=(|f|-N)_+(1+|u|)\leq\! |f|(1+|u|)\in L^1(\Omega_T),\\
			(|V(Xu)|-N)_+^2\leq\! |V(Xu)|^2=|Xu|^p\in L^1(\Omega_T),
		\end{cases}
	\end{align*}
	and both integrands converge to zero almost everywhere in $\Omega_T$, we have from the dominated convergence theorem that
	\begin{align*}
		\int_{\Omega_T}|T_N(f)-f|(1+|u|)dxdt+\int_{\Omega_T}(|V(Xu)|-N)_+^2dxdt\longrightarrow0,\quad\text{as }N\rightarrow\infty.
	\end{align*}
	This, combined with \eqref{AE16} and Gronwall's inequality, gives that
	\begin{align*}
		&\sup_{0\le t\le T}
		\|u_N(\cdot,t)-u(\cdot,t)\|_{L^2(\Omega)}^2\\
		&\leq\! Ce^{\frac{L^2(1+c_p)T}{c_p}}
		\bigg(
		\int_{\Omega_T}|T_N(f)-f|(1+|u|)dxdt
		+\int_{\Omega_T}(|V(Xu)|-N)_+^2dxdt
		\bigg)
		\longrightarrow0,
	\end{align*}
	as $N\to\infty$. In particular, passing to a subsequence, still denoted by $\{u_N\}$, we have
	\begin{align*}
		u_N\longrightarrow u,\quad\text{a.e. in }\Omega_T,\quad \text{as }N\rightarrow\infty,
	\end{align*}
	which, together with \eqref{AE12}, shows that
	\begin{align*}
		\|u\|_{L^\infty(\Omega_T)}\leq\!\liminf_{N\to\infty}
		\|u_N\|_{L^\infty(\Omega_T)}\leq\!\mathcal Q_1+
		C\bigl(\mathcal Q_2+\mathcal Q_2^{\kappa/\sigma}\bigr).
	\end{align*}
	Therefore, the proof of \eqref{AQ11} is complete.
	
\end{proof}

\section{Time derivative estimate for the homogeneous solution}\label{SEC003}
For $x_0\in\HH^n$ and $r>0$, we define the Carnot--Carath\'eodory ball of radius $r$ centered at $x_0$ by
\begin{align*}
B_r(x_0):=\{x\in\HH^n:d_H(x,x_0)<r\}.
\end{align*}
For simplicity, denote $B_r=B_r(0)$.\ By left invariance and homogeneity, we have $|B_r(x_0)|=|B_1|r^\theta$, where $\theta=2n+2$. Define
\begin{align}\label{AE52}
	M=\mathcal{Q}_1+C\big(\mathcal{Q}_2+\mathcal{Q}_2^{\kappa/\sigma}\big),
\end{align}
where $\mathcal{Q}_{1},\mathcal{Q}_{2},\kappa,\sigma$ are defined by \eqref{AE10}--\eqref{AE05}, the constant $C$ is as in \eqref{AQ11}.\ For each $a\in[0,T)$, consider the homogeneous problem as follows:
\begin{equation}\label{AQ17}
	\begin{cases}
		w_t-\Div\! A_p(Xw)=0,&\text{in }\Omega\times(a,T),\\
		w=g\;\,\text{or}\;\, A_p(Xw)\cdot\nu_H=0,&\text{on }\partial\Omega\times(a,T),\\
		w(\cdot,a)=u(\cdot,a),&\text{in }\Omega,
	\end{cases}
\end{equation}
where $u$ is the solution of \eqref{AQ01}.\ Testing \eqref{AQ17} with $(|w(x,t)|-M)_+$, justified by Steklov averaging, we have from Theorem \ref{lem:global-bound} that
\begin{align*}
	\frac12\int_\Omega (|w(x,t)|-M)_+^2dx+\int_{(\Omega\times(a,t))\cap \{|w|>M\}}|Xw|^pdxd\tau=0,
\end{align*}
which implies that
\begin{align}\label{AE17}
	\|w(\cdot,t)\|_{L^\infty(\Omega)}\leq\! M,
	\quad\text{for }t\in[a,T].
\end{align}

The following lemma establishes a spatially global $L^{\infty}$ estimate for the time derivative of the homogeneous solution. 
\begin{lemma}\label{lem:restart}
	For every $1<p<\infty$, $n\geq1$ and $a\in[0,T)$, let $w\in C([a,T];L^2(\Omega))\cap L^p((a,T);HW^{1,p}(\Omega))$ be the solution of \eqref{AQ17}.\ Then we have
	\begin{equation}\label{AQ18}
		\|(t-a)\partial_t w\|_{L^\infty(\Omega\times(a,T))}
		\leq\! CM,
	\end{equation}
	where $C=C(p,n,\Omega,T)$ and $M$ is defined by \eqref{AE52}.\ In particular, for every $0<h\leq T-a$,
	\begin{equation}\label{AQ19}
		\|\partial_t w\|_
		{L^\infty(\Omega\times(a+h/2,\min\{a+2h,T\}))}
		\leq\!CM/h,
	\end{equation}
	and, for all $t,\tilde{t}\in[a+h/2,\min\{a+2h,T\}]$,
	\begin{equation}\label{AQ20}
		\|w(\cdot,t)-w(\cdot,\tilde{t})\|_{L^\infty(\Omega)}
		\leq\! CM|t-\tilde{t}|/h.
	\end{equation}
\end{lemma}

\begin{remark}
Although the result in \eqref{AQ18} for $p=2$ can also be derived from classical heat kernel estimates, we give an alternative proof by using energy estimates and Moser iteration in the following.
\end{remark}

\begin{proof}
	Since \eqref{AQ19}--\eqref{AQ20} follows directly from \eqref{AQ18}, it remains to prove \eqref{AQ18}.\ In the following we treat the nonlinear and linear cases separately.
	
\noindent{\bf Step 1.}\ Proof of \eqref{AQ18} in the case when $p\in(1,2)\cup(2,\infty)$.\ To this end, we follow the approach developed in \cite{HLZ202601,HLZ202602}, which combines the time-rescaling technique with an $L^\infty$ comparison estimate. For $\lambda>0$ and $x\in\Omega$, define
	\begin{align*}
		w_\lambda(x,t)
		=\lambda w(x,a+\lambda^{p-2}(t-a)),
	\end{align*}
	whenever $a<t<T$ and $a+\lambda^{p-2}(t-a)<T$. Then $w_{\lambda}$ solves
	\begin{align*}
		&\partial_t w_\lambda-\Div\! A_p(Xw_\lambda)=0,
	\end{align*}
	in the sense of distributions. Since $|w|\le M$, we have
	\begin{align*}
		|w_\lambda(x,a)-w(x,a)|=\!|\lambda-1||u(\cdot,a)|\leq\! M|\lambda-1|.
	\end{align*}
	For the Dirichlet problem, the time independence of $g$ implies that
	\begin{align*}
		|w_\lambda-w|=|\lambda-1||g|\leq\! M|\lambda-1|,\quad\text{on }\partial\Omega\times
		\big(a,\min\{T,a+\lambda^{2-p}(T-a)\}\big),
	\end{align*}
	whereas the homogeneous Neumann condition is preserved on the lateral boundary under the rescaling.\ Comparison with $w\pm M|\lambda-1|$ therefore yields that for $0\leq\tau\leq\min\{1,\lambda^{2-p}\}(T-a),$
	\begin{align}\label{AE18}
		\|\lambda w(\cdot,a+\lambda^{p-2}\tau)-w(\cdot,a+\tau)\|_{L^\infty(\Omega)}\leq\! M|\lambda-1|.
	\end{align}
	For $0<\tau<\tau+k\le T-a$, choose
	\begin{align*}
		\lambda=\Big(1+\frac{k}{\tau}\Big)^{1/(p-2)}.
	\end{align*}
	Hence, a consequence of the triangle inequality, \eqref{AE17} and \eqref{AE18} leads to that
	\begin{align*}
		&\|w(\cdot,a+\tau+k)-w(\cdot,a+\tau)\|_{L^\infty(\Omega)}\\
		&\leq\! |\lambda-1|
		\|w(\cdot,a+\tau+k)\|_{L^\infty(\Omega)}+\|\lambda w(\cdot,a+\tau+k)-w(\cdot,a+\tau)\|_{L^\infty(\Omega)}\notag\\
		&\leq\! 2M|\lambda-1|,
	\end{align*}
	and
	\begin{align*}
		&\lambda\|w(\cdot,a+\tau+k)
		-w(\cdot,a+\tau)\|_{L^\infty(\Omega)}\\
		&\leq\!\|\lambda w(\cdot,a+\tau+k)
		-w(\cdot,a+\tau)\|_{L^\infty(\Omega)}+|\lambda-1|
		\|w(\cdot,a+\tau)\|_{L^\infty(\Omega)}\leq\! 2M|\lambda-1|.
	\end{align*}
	Combining these two estimates, we have
	\begin{align*}
		&\|w(\cdot,a+\tau+k)-w(\cdot,a+\tau)\|_{L^\infty(\Omega)}\leq\! 2M\min\{1,\lambda^{-1}\}|\lambda-1|\\
		&\leq\!2M\bigg(1-\Big(1+\frac{k}{\tau}\Big)^{-1/|p-2|}\bigg)=\frac{2M}{|p-2|}\int_0^{k/\tau}(1+r)^{-1-1/|p-2|}dr\leq\!\frac{2M}{|p-2|}\frac{k}{\tau}.
	\end{align*}
	Setting $t=a+\tau$, we obtain
	\begin{align}\label{AE19}
		\Big\|
		(t-a)\frac{w(\cdot,t+k)-w(\cdot,t)}{k}
		\Big\|_{L^\infty(\Omega\times(a,T-k))}
		\leq\!\frac{2M}{|p-2|}.
	\end{align}
	For any $\varphi\in C_0^\infty(\Omega\times(a,T))$, we have from \eqref{AE19} that
	\begin{align*}
		&\bigg|\int_{\Omega\times(a,T)}w\partial_t\bigl((t-a)\varphi\bigr)dxdt\bigg|\\
		&=\bigg|\lim_{k\rightarrow0}
		\int_{\Omega\times(a,T-k)}
		(t-a)\frac{w(x,t+k)-w(x,t)}{k}
		\varphi dxdt\bigg|\leq\!\frac{2M}{|p-2|}
		\|\varphi\|_{L^1(\Omega\times(a,T))}.
	\end{align*}
	Hence, by density and $L^1$--$L^\infty$ duality, we obtain
	\begin{align*}
		\|(t-a)\partial_t w\|_{L^\infty(\Omega\times(a,T))}\leq\!\frac{2M}{|p-2|}.
	\end{align*}
	This proves \eqref{AQ18}.
	
	\noindent{\bf Step 2.}\ Proof of \eqref{AQ18} in the case when $p=2$.	
	In the Dirichlet case, let
	\begin{align*}
		G=\operatorname*{arg\,min}_{v-g\in HW_0^{1,2}(\Omega)}
		\int_\Omega|Xv|^2\,dx.
	\end{align*}
	Then
	\begin{align*}
		G-g\in HW_0^{1,2}(\Omega),\quad
		\int_\Omega XG\cdot X\varphi\,dx=0,
		\quad\text{for every }\varphi\in HW_0^{1,2}(\Omega).
	\end{align*}
	Since $|g|\leq M$, taking $\varphi=\pm(\pm G-M)_+$, we have
	\begin{align*}
		\int_\Omega|X(\pm G-M)_+|^2dx
		=\int_{\{\pm G>M\}}|XG|^2dx=0.
	\end{align*}
	Hence $|G|\leq M$ by the horizontal Poincar\'e inequality.\ In the Neumann case, let $G=0$.
	
	Setting $v:=w-G$, we have
	\begin{align*}
		\begin{cases}
			\partial_t v-\Div(Xv)=0,
			&\text{in }\Omega\times(a,T),\\
			v=0\;\,\text{or}\;\,Xv\cdot\nu_H=0,
			&\text{on }\partial\Omega\times(a,T),
		\end{cases}
	\end{align*}
	together with $ |v|\leq2M$ and $\partial_t v=\partial_t w$.\ Fix $x_0\in\overline\Omega$ and $t_0\in(a,T]$.\ For $R>0$, define
	\begin{align*}
		l=\frac18\min\{1,\sqrt{t_0-a}\},\quad
		I_R=(t_0-R^2,t_0),\quad
		\mathcal C_R^\Omega
		=(\Omega\cap B_R(x_0))\times I_R.
	\end{align*}
	Let $\varrho\in C_0^\infty((0,1))$ satisfy
	\begin{align*}
		\varrho\geq0,\quad
		\int_0^1\varrho(t)dt=1,\quad
		\varrho_\varepsilon(t)
		=\frac1\varepsilon
		\varrho\Big(\frac{t}{\varepsilon}\Big),\quad\varepsilon>0.
	\end{align*}
	For $0<\varepsilon<l^2$, define
	\begin{align*}
		v_\varepsilon(x,\tau)=\int_0^\varepsilon
		\varrho_\varepsilon(t)v(x,\tau-t)dt,
		\quad (x,\tau)\in\Omega\times I_{4l}.
	\end{align*}
	Since $t_0-16l^2-\varepsilon>a$, the above time mollification is well defined.\ By linearity, we have
	\begin{align*}
		\begin{cases}
			\partial_\tau v_\varepsilon-\Div(Xv_\varepsilon)=0,
			&\text{in }\Omega\times I_{4l},\\
			v_\varepsilon=0\;\,\text{or}\;\,
			Xv_\varepsilon\cdot\nu_H=0,
			&\text{on }\partial\Omega\times I_{4l}.
		\end{cases}
	\end{align*}
	Moreover,
	\begin{align*}
		|v_\varepsilon|\leq\!2M,\quad
		|\partial_\tau v_\varepsilon|
		\leq\!2M\int_0^\varepsilon
		|\varrho_\varepsilon'(t)|dt
		\leq\!\frac{CM}{\varepsilon}.
	\end{align*}
	For $0<r<R\leq4l$, choose a cutoff function $\eta$ supported spatially in $B_R(x_0)$, vanishing near $\tau=t_0-R^2$, and satisfying
	\begin{align*}
		0\leq\eta\leq1,\quad
		\eta=1\quad\text{in }\mathcal C_r^\Omega,\quad|X\eta|\leq\frac{C}{R-r},\quad
		|\partial_\tau\eta|\leq\frac{C}{(R-r)^2}.
	\end{align*}
	The cutoff $\eta$ need not vanish on $\partial\Omega$, since both $v_\varepsilon$ and $\partial_\tau v_\varepsilon$ satisfy homogeneous boundary conditions.\ Take $r=3l$ and $R=4l$.\ Then testing the equation for $v_\varepsilon$ with $\eta^2v_\varepsilon$, we have from Young's inequality that
	\begin{align*}
		&\frac12\frac{d}{d\tau}
		\int_\Omega\eta^2v_\varepsilon^2dx
		+\int_\Omega\eta^2|Xv_\varepsilon|^2dx=\int_\Omega
		\eta\partial_\tau\eta\,v_\varepsilon^2dx
		-2\int_\Omega\eta v_\varepsilon Xv_\varepsilon\cdot X\eta dx\\
		&\leq\!\frac12\int_\Omega
		\eta^2|Xv_\varepsilon|^2dx+\int_\Omega
		\bigl(|\eta\partial_\tau\eta|+2|X\eta|^2\bigr)
		v_\varepsilon^2dx,
	\end{align*}
	which leads to that
	\begin{align}\label{AE35}
		\int_{\mathcal C_{3l}^\Omega}
		|Xv_\varepsilon|^2dxd\tau
		\leq\! Cl^{-2}
		\int_{\mathcal C_{4l}^\Omega}
		|v_\varepsilon|^2dxd\tau\leq\! CM^2l^{-2}|\mathcal C_{4l}^\Omega|.
	\end{align}
	Next, choosing $r=2l,\,R=3l$, and testing the same equation with $\eta^2\partial_\tau v_\varepsilon$, it follows that
	\begin{align*}
		&\int_\Omega\eta^2|\partial_\tau v_\varepsilon|^2dx
		+\frac12\frac{d}{d\tau}
		\int_\Omega\eta^2|Xv_\varepsilon|^2dx=\!\int_\Omega
		\eta\partial_\tau\eta|Xv_\varepsilon|^2dx
		-2\int_\Omega
		\eta\partial_\tau v_\varepsilon
		Xv_\varepsilon\cdot X\eta dx\\
		&\leq\!\frac12\int_\Omega
		\eta^2|\partial_\tau v_\varepsilon|^2dx+\int_\Omega
		\bigl(|\eta\partial_\tau\eta|+2|X\eta|^2\bigr)
		|Xv_\varepsilon|^2dx.
	\end{align*}
	This, combined with \eqref{AE35}, shows that
	\begin{align}\label{AE37}
		\int_{\mathcal C_{2l}^\Omega}
		|\partial_\tau v_\varepsilon|^2dxd\tau\leq\! Cl^{-2}\int_{\mathcal C_{3l}^\Omega}
		|Xv_\varepsilon|^2dxd\tau\leq\! CM^2l^{-4}|\mathcal C_{4l}^\Omega|\leq\! CM^2l^{\theta-2},
	\end{align}
	where we have used
	\begin{align*}
		|\mathcal C_{4l}^\Omega|=\!(4l)^2|\Omega\cap B_{4l}(x_0)|\leq\!(4l)^2|B_{4l}(x_0)|
		=\!|B_1|(4l)^{\theta+2},\quad\theta=\!2n+2.
	\end{align*}
	Denote $z=\partial_\tau v_\varepsilon$. Then $z$ solves
	\begin{align*}
		\begin{cases}
			\partial_\tau z-\Div(Xz)=0,
			&\text{in }\Omega\times I_{4l},\\
			z=0\;\,\text{or}\;\,Xz\cdot\nu_H=0,
			&\text{on }\partial\Omega\times I_{4l}.
		\end{cases}
	\end{align*}
	For $1\leq\bar b<\bar c\leq2$, choose the above cutoff function $\eta$ with $r=\bar b l$ and $R=\bar c l$. Since $z$ is bounded for each fixed $\varepsilon>0$, testing the equation for $z$ with $\eta^2|z|^{j-2}z$, $j\geq2$,  we deduce
	\begin{align*}
		&\frac1j\frac{d}{d\tau}
		\int_\Omega\eta^2|z|^jdx
		+(j-1)\int_\Omega
		\eta^2|z|^{j-2}|Xz|^2dx\\
		&=\frac2j\int_\Omega
		\eta\partial_\tau\eta|z|^jdx
		-2\int_\Omega
		\eta|z|^{j-2}zXz\cdot X\eta dx,
	\end{align*}
	which, combined with Young's inequality, gives that
	\begin{align*}
		&\frac{d}{d\tau}
		\int_\Omega\eta^2|z|^j dx
		+\frac{2(j-1)}j
		\int_\Omega\eta^2
		\big|X(|z|^{j/2})\big|^2 dx\notag\\
		&\leq\!2\int_\Omega
		\Big(
		|\eta\partial_\tau\eta|
		+\frac{j}{j-1}|X\eta|^2
		\Big)|z|^j dx.
	\end{align*}
	This, together with the fact that
	\begin{align*}
		\frac{2(j-1)}j\geq1,\quad
		\frac{j}{j-1}\leq2,\quad
		\big|X\big(\eta|z|^{j/2}\big)\big|^2
		\leq2\eta^2\big|X\big(|z|^{j/2}\big)\big|^2
		+2|X\eta|^2|z|^j,
	\end{align*}
	shows that
	\begin{align}\label{AE36}
		&\operatorname*{ess\,sup}_{\tau\in I_{\bar c l}}
		\int_\Omega\eta^2|z|^jdx
		+\int_{\mathcal C_{\bar c l}^\Omega}
		\big|X\big(\eta|z|^{j/2}\big)\big|^2dxd\tau\notag\\
		&\leq\! C\int_{\mathcal C_{\bar c l}^\Omega}
		\bigl(|\eta\partial_\tau\eta|+|X\eta|^2\bigr)
		|z|^jdxd\tau\leq\frac{C}{(\bar c-\bar b)^2l^2}
		\int_{\mathcal C_{\bar c l}^\Omega}
		|z|^j dxd\tau,
	\end{align}
	where $C$ is independent of $j$ and $\varepsilon$.\ Set $\chi=1+2/\theta$ and $\vartheta=1/\chi$.\ Observe that
	\begin{align*}
		\frac1{2\chi}
		=\frac{1-1/\chi}{2}
		+\frac1\chi\left(\frac12-\frac1\theta\right).
	\end{align*}
Then applying \eqref{AQ10} to $\eta|z|^{j/2}$, we deduce from \eqref{AE36} that
	\begin{align*}
		&\int_{\mathcal C_{\bar b l}^\Omega}
		|z|^{j\chi}dxd\tau\leq\int_{\mathcal C_{\bar c l}^\Omega}
		\bigl(\eta^2|z|^j\bigr)^\chi dxd\tau\notag\\
		&\leq\! C\bigg(
		\operatorname*{ess\,sup}_{\tau\in I_{\bar c l}}
		\int_\Omega\eta^2|z|^j\,dx
		\bigg)^{2/\theta}\int_{\mathcal C_{\bar c l}^\Omega}
		\big(
		\big|X(\eta|z|^{j/2})\big|^2+\eta^2|z|^j
		\big)dxd\tau\\
		&\leq\!\bigg(
		\frac{C}{(\bar c-\bar b)^2l^2}
		\int_{\mathcal C_{\bar c l}^\Omega}
		|z|^j dxd\tau
		\bigg)^\chi,
	\end{align*}
	where we have used $(\bar c-\bar b)l\leq1$ in the last inequality. Consequently, we have
	\begin{align*}
		\|z\|_{L^{j\chi}(\mathcal C_{\bar b l}^\Omega)}
		\leq\!\bigg(
		\frac{C}{(\bar c-\bar b)^2l^2}
		\bigg)^{1/j}
		\|z\|_{L^j(\mathcal C_{\bar c l}^\Omega)}.
	\end{align*}
	For $i\geq0$, let $j_i=2\chi^i$ and $\bar b_i=1+2^{-i}$. By picking $j=j_i$, $\bar b=\bar b_{i+1}$ and $\bar c=\bar b_i$ in the preceding inequality, we obtain
	\begin{align*}
		\|z\|_{L^{j_{i+1}}(\mathcal C_{\bar b_{i+1}l}^\Omega)}\leq\!\bigg(\frac{C2^{2i+2}}{l^2}\bigg)^{1/j_i}
		\|z\|_{L^{j_i}(\mathcal C_{\bar b_i l}^\Omega)}.
	\end{align*}
	Since
	\begin{align*}
		\sum_{i=0}^\infty\frac2{j_i}
		=\sum_{i=0}^\infty\frac1{\chi^i}
		=\frac{\chi}{\chi-1},\quad
		\sum_{i=0}^\infty\frac{i+1}{j_i}
		=\frac12\sum_{i=0}^\infty\frac{i+1}{\chi^i}
		=\frac{\chi^2}{2(\chi-1)^2}<\infty,
	\end{align*}
	we have from iteration and \eqref{AE37} that
	\begin{align}\label{AE39}
		\|\partial_\tau v_\varepsilon\|_
		{L^\infty(\mathcal C_l^\Omega)}
		&\leq\prod_{i=0}^\infty
		\left(\frac{C2^{2i+2}}{l^2}\right)^{1/j_i}
		\|\partial_\tau v_\varepsilon\|_
		{L^2(\mathcal C_{2l}^\Omega)}\leq\! Cl^{-(\theta+2)/2}
		\|\partial_\tau v_\varepsilon\|_
		{L^2(\mathcal C_{2l}^\Omega)}\notag\\
		&\leq\! CMl^{-(\theta+2)/2}l^{(\theta-2)/2}=CMl^{-2},\quad C=C(n,\Omega).
	\end{align}
	
	Since $G$ is independent of time and $v_\varepsilon\to w-G$ in $L^2(\mathcal C_l^\Omega)$, we obtain from \eqref{AE39} that for every $\varphi\in C_0^\infty(\mathcal C_l^\Omega)$,
	\begin{align*}
		&\bigg|\int_{\mathcal C_l^\Omega}
		w\partial_\tau\varphi dxd\tau\bigg|=\bigg|\int_{\mathcal C_l^\Omega}
		(w-G)\partial_\tau\varphi\,dxd\tau\bigg|=\bigg|\lim_{\varepsilon\rightarrow0}
		\int_{\mathcal C_l^\Omega}
		v_\varepsilon\partial_\tau\varphi dxd\tau\bigg|\\
		&=\bigg|\lim_{\varepsilon\rightarrow0}
		\int_{\mathcal C_l^\Omega}
		\partial_\tau v_\varepsilon\varphi dxd\tau\bigg|\leq\! CMl^{-2}
		\|\varphi\|_{L^1(\mathcal C_l^\Omega)}.
	\end{align*}
	By density and $L^1$--$L^\infty$ duality, it follows that
	\begin{align*}
		\|\partial_\tau w\|_{L^\infty(\mathcal C_l^\Omega)}
		\leq\! CMl^{-2}.
	\end{align*}
	Recalling that
	$l=\frac18\min\{1,\sqrt{t_0-a}\}$, we obtain
	\begin{align*}
		\|(\tau-a)\partial_\tau w\|_
		{L^\infty(\mathcal C_l^\Omega)}\leq\! CM(t_0-a)l^{-2}\leq\!64CM\max\{1,T\}.
	\end{align*}
As $x_0\in\overline\Omega$ and $t_0\in(a,T]$ vary, these cylinders cover $\Omega\times(a,T)$.\ Taking a countable subcover, we conclude that
	\begin{align*}
		\|(t-a)\partial_t w\|_{L^\infty(\Omega\times(a,T))}
		\leq\! C(n,\Omega,T)M.
	\end{align*}
	This proves \eqref{AQ18} for $p=2$.

\end{proof}

\section{$L^\infty$ comparison with the homogeneous counterpart}\label{SEC005}

For an open interval $I\subset(0,T)$ and
$v\in L^p(I;HW^{1,p}(\Omega))$, define
\begin{align*}
	\mathcal L v:=\partial_t v-\Div\! A_p(Xv),
	\quad\text{in }\mathcal D'(\Omega\times I),
\end{align*}
where $\mathcal D'(\Omega\times I)$ denotes the space of distributions on $\Omega\times I$, i.e., the continuous dual of $C_0^\infty(\Omega\times I)$. More precisely, for every $\varphi\in C_0^\infty(\Omega\times I)$, let
\begin{align*}
	\langle\mathcal L v,\varphi\rangle
	:=\int_{\Omega\times I}
	\bigl(-v\partial_t\varphi
	+A_p(Xv)\cdot X\varphi\bigr)dxdt.
\end{align*}
Write
\begin{align}\label{AE26}
	h_0=\frac{1}{16(1+M)^2},
	\quad
	\rho(t)=\sqrt{t-a},\quad 0\leq a<t\leq T,
\end{align}
where $M$ is defined by \eqref{AE52}. For $\mathfrak{G}\geq M^2+1$ to be chosen later, define 
\begin{align}\label{AE32}
	U_\pm=w\pm\rho(t)(\mathfrak{G}-w^2),
	\quad\text{in }
	\Omega\times[a,\min\{a+h_0,T\}],
\end{align}
where $w$ is the solution of \eqref{AQ17}.\ Since $|w|\le M$, it follows that $1\leq\! \mathfrak{G}-w^2\leq\! \mathfrak{G}$. Then we obtain
\begin{align}\label{AE27}
	U_-\leq w\le U_+,\quad
	|U_\pm-w|\leq\! \mathfrak{G}\sqrt{t-a},\quad U_\pm(\cdot,a)=w(\cdot,a)=u(\cdot,a),
\end{align}
where $u$ is the solution of \eqref{AQ01}.\ Moreover, on $\partial\Omega\times(a,\min\{a+h_0,T\})$, we have
\begin{align}\label{AE28}
	U_-\leq g\leq U_+,\quad A_p(XU_\pm)\cdot\nu_H=(1\mp2\rho w)^{p-1}A_p(Xw)\cdot\nu_H=0.
\end{align}

We next show that the quadratic perturbations $U_\pm$ of the homogeneous solution $w$ provide upper and lower barriers that allow us to control the gradient-dependent lower-order term in the subsequent comparison argument.
\begin{lemma}\label{lem:barriers}
	For $a\in[0,T)$, one can choose a constant $\mathfrak{G}=\mathfrak{G}(p,M,L)>0$ such that
	\begin{align}\label{AQ21}	
		\begin{cases}	
			\pm\mathcal L U_{\pm}\geq L|XU_{\pm}|^{p/2},\quad \pm w\leq\pm U_{\pm},&\text{in }\Omega\times(a,\min\{a+h_0,T\}),\\
			U_-\leq g\leq U_+,\;\, A_p(XU_\pm)\cdot\nu_H=0,&\text{on }\partial\Omega\times(a,\min\{a+h_0,T\}),\\
			U_\pm(\cdot,a)=w(\cdot,a)=u(\cdot,a),&\text{in }\Omega,
		\end{cases}
	\end{align}
	where $h_{0}$ and $U_{\pm}$ are, respectively, defined in \eqref{AE26} and \eqref{AE32}.
\end{lemma}

\begin{proof}
	In light of \eqref{AE27}--\eqref{AE28}, it suffices to prove $\pm\mathcal L U_{\pm}\geq L|XU_{\pm}|^{p/2}$	in $\Omega\times(a,\min\{a+h_0,T\}).$ In the following we proceed in two steps to complete the proof. 
	
	\noindent{\bf Step 1.}\ For simplicity, denote $\Phi_\pm=1\mp2\rho w.$ A direct calculation shows that
	\begin{align*}
	\begin{cases}	
		2\rho|w|\le2M\sqrt{h_0}
		=\frac{M}{2(1+M)}<\frac12,\quad	\frac12\le\Phi_\pm\le\frac32,\quad X\Phi_\pm=\mp2\rho Xw,\\[0.5mm]
		XU_\pm=\Phi_\pm Xw,\quad
		A_p(XU_\pm)
		=|\Phi_\pm Xw|^{p-2}\Phi_\pm Xw
		=\Phi_\pm^{p-1}A_p(Xw).
	\end{cases}	
	\end{align*}
For every $I\Subset(a,\min\{a+h_0,T\})$, it follows from \eqref{AQ18} that $\partial_t w\in L^\infty(\Omega\times I)$. Thus, we have
	\begin{align*}
		\partial_t U_\pm
		=\partial_t w\pm\rho'(t)(\mathfrak{G}-w^2)
		\mp2\rho w\partial_t w=\Phi_\pm\partial_t w
		\pm(\mathfrak{G}-w^2)/(2\rho).
	\end{align*}
	Let $\varphi\in C_0^1(I;L^2(\Omega))\cap L^p(I;\mathcal V_{p})\cap L^\infty(\Omega\times I)$, with zero lateral trace in the Dirichlet case and
	no restriction on its lateral trace in the Neumann case.\ Testing \eqref{AQ17} with $\Phi_\pm^{p-1}\varphi$,  we obtain
	\begin{align*}
		0={}&\int_{\Omega\times I}
		\Phi_\pm^{p-1}\partial_t w\varphi dxdt+\int_{\Omega\times I}
		A_p(Xw)\cdot X(\Phi_\pm^{p-1}\varphi)dxdt\\
		={}&\int_{\Omega\times I}
		\Phi_\pm^{p-1}\partial_t w\varphi dxdt+\int_{\Omega\times I}
		\Phi_\pm^{p-1}A_p(Xw)\cdot X\varphi dxdt\notag\\
		&+(p-1)\int_{\Omega\times I}
		\Phi_\pm^{p-2}A_p(Xw)\cdot X\Phi_\pm\varphi dxdt\\
		={}&\int_{\Omega\times I}
		\Phi_\pm^{p-1}\partial_t w \varphi dxdt+\int_{\Omega\times I}
		A_p(XU_\pm)\cdot X\varphi dxdt\notag\\
		&\mp2(p-1)\int_{\Omega\times I}
		\rho\Phi_\pm^{p-2}|Xw|^p\varphi dxdt.
	\end{align*}
	Combining the preceding identities, we deduce
	\begin{equation}\label{AQ22}
		\begin{aligned}
			\mathcal L U_\pm=\pm\frac{\mathfrak{G}-w^2}{2\rho}
			+(\Phi_\pm-\Phi_\pm^{p-1})\partial_t w\pm2(p-1)\rho\Phi_\pm^{p-2}|Xw|^p,
		\end{aligned}
	\end{equation}
	in the weak sense.
	
	\noindent{\bf Step 2.}\ Since $1/2\le\Phi_\pm\le3/2$ and $|\Phi_{\pm}-1|\leq2\rho M$, we have
	\begin{align*}
		|\Phi_\pm-\Phi_\pm^{p-1}|&=\!|p-2|\Phi_\pm
		\bigg|\int_1^{\Phi_\pm}r^{p-3}dr\bigg|\leq |p-2|\Phi_\pm|\Phi_\pm-1|
		\max_{1/2\le r\le3/2}r^{p-3}\notag\\
		&\leq\!3|p-2|\rho M
		\max_{1/2\le r\le3/2}r^{p-3}.
	\end{align*}
	This, together with \eqref{AQ18} and $\rho^2=t-a$, leads to that
	\begin{align*}
		|\Phi_\pm-\Phi_\pm^{p-1}|\,|\partial_t w|&\leq\!3|p-2|\rho M
		\max_{1/2\le r\le3/2}r^{p-3}
		\frac{2M}{|p-2|(t-a)}\notag\\
		&\leq\!\frac{6M^2}{\rho}
		\max_{1/2\le r\le3/2}r^{p-3}
		=:\frac{C_{p,M}}{\rho}.
	\end{align*}
	From Young's inequality, we have
	\begin{align*}
		&L|XU_\pm|^{p/2}
		=L\Phi_\pm^{p/2}|Xw|^{p/2}=\sqrt{2(p-1)\rho}\Phi_\pm^{(p-2)/2}|Xw|^{p/2}
		\frac{L\Phi_\pm}{\sqrt{2(p-1)\rho}}\\
		&\leq\!2(p-1)\rho\Phi_\pm^{p-2}|Xw|^p
		+\frac{L^2\Phi_\pm^2}{8(p-1)\rho}\leq\!2(p-1)\rho\Phi_\pm^{p-2}|Xw|^p
		+\frac{9L^2}{32(p-1)\rho}.
	\end{align*}
	Substituting these two inequalities into \eqref{AQ22}, we obtain
	\begin{align*}
		\pm\mathcal L U_\pm
		&=\!\frac{\mathfrak{G}-w^2}{2\rho}
		\pm(\Phi_\pm-\Phi_\pm^{p-1})\partial_t w+2(p-1)\rho\Phi_\pm^{p-2}|Xw|^p\\
		&\geq\!\frac{\mathfrak{G}-M^2}{2\rho}
		-\frac{C_{p,M}}{\rho}
		+2(p-1)\rho\Phi_\pm^{p-2}|Xw|^p\\
		&\geq\! L|XU_\pm|^{p/2}
		+\frac1{2\rho}\bigg(
		\mathfrak{G}-M^2-2C_{p,M}
		-\frac{9L^2}{16(p-1)}
		\bigg).
	\end{align*}
	By choosing
	\begin{align}\label{AE51}
		\mathfrak{G}:=M^2+2C_{p,M}
		+\frac{9L^2}{16(p-1)}+1,
	\end{align}
	we conclude that
	\begin{align*}
		\pm\mathcal L U_\pm
		\ge L|XU_\pm|^{p/2}
		+\frac1{2\rho}
		\ge L|XU_\pm|^{p/2},
	\end{align*}
	which proves \eqref{AQ21}.
	
\end{proof}

With the aim of establishing the $L^\infty$ comparison estimate between the original solution and its homogeneous counterpart via De Giorgi iteration, we first derive an $L^q$ comparison estimate to control the initial superlevel set measure.
\begin{prop}\label{prop:comparison}
	For every $a\in[0,T)$ and $a<t\le\min\{a+h_0,T\}$, we have
	\begin{equation}\label{AQ23}
		\big\|\big(|(u-w)(\cdot,t)|-(\mathfrak{G}-w^2)\sqrt{t-a}\big)_+\big\|_{L^q(\Omega)}
		\leq\! C (t-a)^{1-1/s}
		\|\psi\|_{L^s((a,t);L^q(\Omega))},
	\end{equation}
	where $C=C(p,q,L,T)$, $\mathfrak{G}$ is given in \eqref{AE51}, the ranges of $q,s$ are given by \eqref{AQ03}, $u$ and $w$ are the solutions of \eqref{AQ01} and \eqref{AQ17}, respectively.
\end{prop}

\begin{proof}
	We first estimate $(u-U_+)_+=\max\{u-U_{+},0\}$.\ For simplicity, set $z=(u-U_+)_+$. By \eqref{AQ21}, we obtain
	\begin{align*}
		z(\cdot,a)=\bigl(u(\cdot,a)-U_+(\cdot,a)\bigr)_+=0,
		\quad\text{in }\Omega.
	\end{align*}
	In the Dirichlet case, we have
	\begin{align*}
		z=(g-U_+)_+=0,
		\quad\text{on }\partial\Omega\times(a,\min\{a+h_0,T\}),
	\end{align*}
	whereas in the Neumann case,
	\begin{align*}
		\bigl(A_p(Xu)-A_p(XU_+)\bigr)\cdot\nu_H=0,
		\quad\text{on }\partial\Omega\times(a,\min\{a+h_0,T\}).
	\end{align*}
	In either case, we have 
	\begin{align*}
		z\in L^p((a,\min\{a+h_0,T\});\mathcal V_{p})
		\cap L^\infty(\Omega\times(a,\min\{a+h_0,T\})),
	\end{align*}
	where $\mathcal{V}_{p}$ is defined by \eqref{AE13}.\ Using \eqref{AQ03} and \eqref{AQ21}, we obtain
	\begin{align}\label{AE33}
		&b(x,t,u,Xu)-\mathcal L U_+\leq\! \psi+L|Xu|^{p/2}-L|XU_+|^{p/2}\notag\\
		&\leq\!\psi+L\bigl(|V(Xu)|-|V(XU_+)|\bigr)\leq\! \psi+L|V(Xu)-V(XU_+)|.
	\end{align}
	From \eqref{AQ09}, it follows that
	\begin{align}\label{AE34}
		\bigl(A_p(Xu)-A_p(XU_+)\bigr)\cdot Xz\geq c_{p}|V(Xu)-V(XU_+)|^2,\;\,\text{on } \{z>0\},
	\end{align}	
where $c_{p}=4(p-1)/p^2$.\ For $\varepsilon>0$ and $q>1$ as in \eqref{AQ03}, denote $\mathcal T_\varepsilon(z)=z(\varepsilon^2+z^2)^{(q-2)/2}.$\ Testing the difference equation for $u-U_+$ with $\mathcal T_\varepsilon(z)$, justified by Steklov averaging, we obtain from \eqref{AE33}--\eqref{AE34} that
	\begin{align*}
		&\frac1q\frac{d}{dt}
		\int_\Omega(\varepsilon^2+z^2)^{q/2}dx+c_{p}\int_{\{z>0\}}
		\mathcal T_\varepsilon'(z)
		|V(Xu)-V(XU_+)|^2dx\\
		&\leq\!\int_\Omega\psi\mathcal T_\varepsilon(z)dx+L\int_{\{z>0\}}
		\mathcal T_\varepsilon(z)|V(Xu)-V(XU_+)|dx.
	\end{align*}
By Young's inequality, we deduce
	\begin{align*}
		&L\mathcal T_\varepsilon(z)
		|V(Xu)-V(XU_+)|\leq\frac{c_{p}}2\mathcal T_\varepsilon'(z)
		|V(Xu)-V(XU_+)|^2
		+\frac{L^2}{2c_{p}}
		\frac{\mathcal T_\varepsilon(z)^2}
		{\mathcal T_\varepsilon'(z)}\\
		&\leq\!\frac{c_{p}}2\mathcal T_\varepsilon'(z)|V(Xu)-V(XU_+)|^2+\frac{p^2L^2}{8(p-1)(q-1)}(\varepsilon^2+z^2)^{q/2}.
	\end{align*}
	Utilizing H\"older's inequality, we have
	\begin{align*}
		\int_\Omega\psi\mathcal T_\varepsilon(z)dx
		\leq\!\int_\Omega
		\psi(\varepsilon^2+z^2)^{\frac{q-1}{2}}dx\leq\!\|\psi(\cdot,t)\|_{L^q(\Omega)}
		\bigg(
		\int_\Omega(\varepsilon^2+z^2)^{\frac{q}{2}}dx
		\bigg)^{\frac{q-1}{q}}.
	\end{align*}
	Consequently, setting
	\begin{align*}
		Y_\varepsilon(t)
		:=\left(
		\int_\Omega(\varepsilon^2+z^2)^{q/2}\,dx
		\right)^{1/q}
		\geq\varepsilon|\Omega|^{1/q}>0,
	\end{align*}
	we deduce from these above facts that
	\begin{align*}
		Y_\varepsilon(t)^{q-1}Y_\varepsilon'(t)\leq\! C(p,q)L^2Y_\varepsilon(t)^q+\|\psi(\cdot,t)\|_{L^q(\Omega)}Y_\varepsilon(t)^{q-1},
	\end{align*}
	where $C(p,q)=p^2/[8(p-1)(q-1)]$. This implies that
	\begin{align*}
		Y_\varepsilon'(t)
		\leq C(p,q)L^2Y_\varepsilon(t)
		+\|\psi(\cdot,t)\|_{L^q(\Omega)}.
	\end{align*}
	Since $z(\cdot,a)=0$ in $\Omega$, we have $Y_\varepsilon(a)=\varepsilon|\Omega|^{1/q}$.\ It then follows from Gronwall's inequality that
	\begin{align*}
		Y_\varepsilon(t)
		\leq\! e^{C(p,q)L^2(t-a)}
		\bigg(
		\varepsilon|\Omega|^{1/q}
		+\int_a^t\|\psi(\cdot,\tau)\|_{L^q(\Omega)}d\tau
		\bigg).
	\end{align*}
	Letting $\varepsilon\rightarrow0$, we conclude that
	\begin{align*}
		\|z(\cdot,t)\|_{L^q(\Omega)}\leq\! e^{C(p,q)L^2(t-a)}
		\int_a^t\|\psi(\cdot,\tau)\|_{L^q(\Omega)}d\tau,\quad\text{for }t\in[a,\min\{a+h_0,T\}].
	\end{align*}
	By \eqref{AQ03} and \eqref{AQ21}, we have
	\begin{align*}
		\mathcal L U_--b(x,t,u,Xu)\leq\!\psi+L\bigl(|V(Xu)|-|V(XU_-)|\bigr)\leq\!\psi+L|V(XU_-)-V(Xu)|.
	\end{align*}
	Then applying the above argument to $(U_--u)_+$, we obtain
	\begin{align*}
		\|(U_--u)_+(\cdot,t)\|_{L^q(\Omega)}
		\leq\! e^{C(p,q)L^2(t-a)}
		\int_a^t\|\psi(\cdot,\tau)\|_{L^q(\Omega)}d\tau,
	\end{align*}
	for every $t\in[a,\min\{a+h_0,T\}].$ Note that $(u-U_+)_+(U_--u)_+=0,$ and
	\begin{align*}
\bigl(|u-w|-(\mathfrak{G}-w^2)\sqrt{t-a}\bigr)_+=(u-U_+)_++(U_--u)_+.
	\end{align*}
	Consequently, it follows from H\"older's inequality that
	\begin{align*}
		&\big\|\bigl(|u-w|-(\mathfrak{G}-w^2)\sqrt{t-a}\big\|_{L^q(\Omega)}\\
		&\leq\!\big(
		\|(u-U_+)_+(\cdot,t)\|_{L^q(\Omega)}^q
		+\|(U_--u)_+(\cdot,t)\|_{L^q(\Omega)}^q
		\big)^{1/q}\\
		&\leq\! 2^{1/q}e^{C(p,q)L^2(t-a)}
		\int_a^t\|\psi(\cdot,\tau)\|_{L^q(\Omega)}d\tau\notag\\
		&\leq\! 2^{1/q}e^{C(p,q)L^2h_0}
		(t-a)^{1/s'}
		\|\psi\|_{L^s((a,t);L^q(\Omega))}\leq\! C\mathcal Q_2(t-a)^{1/s'},\quad s'=s/(s-1),
	\end{align*}
	for every $a<t\leq\min\{a+h_0,T\}$.\ This leads to that \eqref{AQ23} holds.
	
\end{proof}

Building on Proposition~\ref{prop:comparison}, we now establish the desired $L^\infty$ comparison estimate between the original solution $u$ and its homogeneous counterpart $w$ by applying De Giorgi iteration to the differential inequalities satisfied by $u-U_+$ and $U_--u$.
\begin{theorem}\label{prop:lq-time}
	Fix $n\geq1$ and $1<p<\infty$.\ Assume that $u$ is a solution of \eqref{AQ01} and $w$ solves \eqref{AQ17} with $0\leq a<T$.\ Then for every $0<\delta<T$ and $0<h\leq\min\{h_0,T-a\}$ with $h_{0}$ as in \eqref{AE26}, we have
	\begin{align}\label{AE68}
	\sup_{a\leq t\leq a+h}
	\|u(\cdot,t)-w(\cdot,t)\|_{L^\infty(\Omega)}
	\leq\! \overline{C}h^\gamma,
\end{align}	
	where $\overline{C}=\overline{C}(p,n,q,s,L,\Omega,T,\mathcal Q_1,\mathcal Q_2)$ and $\gamma$ is given in \eqref{W01}.
\end{theorem}

\begin{proof}
	\noindent{\bf Step 1.}\ Fix $0\leq a<T$, $0<h\leq\min\{h_0,T-a\}$, where $h_{0}$ is given by \eqref{AE26}.\ For convenience, denote $v:=U_+$ and $b_u:=b(x,t,u,Xu)$, where $U_+$ is given in \eqref{AE32}. For $k\geq0$, define
	\begin{align*}
		&z_k=(u-v-k)_+,\quad
		\mathcal{M}=\frac{1+64M^2}{c_p},
	\end{align*}	
	and
	\begin{align}\label{AE53}		
		&\mathcal{K}=\mathcal{M}+(M-u)^2+(M-v)^2,\quad
		\mathcal H_k(u,v)=\frac12 \mathcal{K} z_k^2,
	\end{align}
where $c_{p}$ is defined in \eqref{AQ09}.\ Pick two test functions as follows:
	\begin{align*}
		\varphi_1=\partial_u\mathcal H_k=\mathcal{K} z_k-(M-u)z_k^2,\quad
		\varphi_2=\partial_v\mathcal H_k=-\mathcal{K} z_k-(M-v)z_k^2.
	\end{align*}
	Let $w$ solve \eqref{AQ17}.\ On $\{z_k>0\}$, we have $-M\leq w\leq v<u\leq M$ and $0<z_k\leq M-v$. Thus it follows that $(M-u)z_k\leq(M-v)^2$, and
	\begin{align*}
		\mathcal{M} z_k\leq\varphi_1\leq Cz_k,\quad
		\varphi_2\leq0,\quad
		\varphi_1+\varphi_2=-(2M-u-v)z_k^2\leq0,
	\end{align*}
	which, together with \eqref{AE33}, reads that	
	\begin{align*}	
		b_u\varphi_1+\varphi_2\mathcal L v=\!(b_u-\mathcal L v)\varphi_1+(\varphi_1+\varphi_2)\mathcal L v\leq\! C\psi z_k+CLz_k|V(Xu)-V(Xv)|.
	\end{align*}
	Therefore, testing the equations for $u$ and $v$ with $\varphi_1$ and $\varphi_2$, respectively, we deduce from Steklov average that for $a\leq t\leq a+h$,
	\begin{align}\label{AE57}
		&\int_\Omega\mathcal H_k(u(x,t),v(x,t))dx+\int_a^t\!\int_\Omega
		\bigl(A_p(Xu)\cdot X\varphi_1+A_p(Xv)\cdot X\varphi_2\bigr)dxd\tau\notag\\
		&=\int_a^t\!\int_\Omega(b_u\varphi_1+\varphi_2\mathcal L v)dxd\tau.
	\end{align}
	
	For simplicity, on $\{z_k>0\}$ we write
\begin{align*}
	J=A_p(Xu)-A_p(Xv),\quad\mathcal{B}=\!|Xu|^p+|Xv|^p,\quad Z=|V(Xu)-V(Xv)|.
\end{align*}
Note that $X\mathcal{K}=-2(M-u)Xu-2(M-v)Xv$, where $\mathcal{K}$ is given by \eqref{AE53}. Then we have
\begin{align*}
	&A_p(Xu)\cdot X\varphi_1+A_p(Xv)\cdot X\varphi_2\\
	&=\!\mathcal{K} J\cdot(Xu-Xv)+z_k^2\mathcal{B}-2z_k\big((M-u)A_p(Xu)+(M-v)A_p(Xv)\big)\cdot(Xu-Xv)\\
	&\quad-2z_k J\cdot\bigl((M-u)Xu+(M-v)Xv\bigr)\\
	&=\!(\mathcal{K}+2z_k(u-v))J\cdot(Xu-Xv)+z_k^2\mathcal{B}-2z_k(2M-u-v)(|Xu|^p-|Xv|^p).
\end{align*}
By \eqref{AQ09} and Young's inequality, we have $J\cdot(Xu-Xv)\geq c_pZ^2$ and
\begin{align*}
\begin{cases}	
\big||Xu|^p-|Xv|^p\big|
	=\big|(V(Xu)+V(Xv))\cdot(V(Xu)-V(Xv))\big|
	\leq\!\sqrt{2\mathcal{B}}Z,\\[1mm]
2z_k(2M-u-v)\big||Xu|^p-|Xv|^p\big|
	\leq\! 8\sqrt2\,M z_k\sqrt{\mathcal{B}}Z
	\leq\!\tfrac12 z_k^2\mathcal{B}+64M^2Z^2.
\end{cases}	
\end{align*}
In light of $u-v>0$ on $\{z_k>0\}$ and $\mathcal{M} c_p=1+64M^2$, it follows from these above facts that
\begin{align}\label{AE59}
	\begin{cases}	
		A_p(Xu)\cdot X\varphi_1+A_p(Xv)\cdot X\varphi_2
		\geq\! Z^2+\tfrac12 z_k^2\mathcal{B},\\[1mm]
		b_u\varphi_1+\varphi_2\mathcal L v
		\leq\! C\psi z_k+\tfrac12 Z^2+CL^2z_k^2.
	\end{cases}	
\end{align}
We next derive an unweighted gradient estimate.\ For $1<p<2$, the map $V\colon\mathbb R^{2n}\to\mathbb R^{2n}$ is a bijection, whose inverse $V^{-1}\colon\mathbb R^{2n}\to\mathbb R^{2n}$ is given by
\begin{align*}
	V^{-1}(P)=
	\begin{cases}
		|P|^{2/p-1}P,& P\in\mathbb R^{2n}\setminus\{0\},\\
		0,& P=0.
	\end{cases}
\end{align*}
Moreover, $V^{-1}\in C^1(\mathbb R^{2n};\mathbb R^{2n})$ with $\nabla_P V^{-1}(0)=0$ and
\begin{align*}
	\nabla_P V^{-1}(P)=|P|^{2/p-1}
	\bigg(I+\left(\frac2p-1\right)
	\frac{P\otimes P}{|P|^2}\bigg),
	\quad P\in\mathbb R^{2n}\setminus\{0\}.
\end{align*}
Consequently, for every $P\in\mathbb R^{2n}$, we have
\begin{align}\label{AE56}	
	\|\nabla_P V^{-1}(P)\|_{\mathrm{op}}
	:=\sup_{\substack{\xi\in\mathbb R^{2n},\,|\xi|=1}}
	|\nabla_P V^{-1}(P)\xi|
	\leq\frac2p|P|^{2/p-1}.
\end{align}
Observe that for every $\tau\in[0,1]$,
\begin{align*}
	|(1-\tau)V(Xv)+\tau V(Xu)|
	\leq\!\max\{|Xu|^{p/2},|Xv|^{p/2}\}
	\leq\!\sqrt{\mathcal{B}}.
\end{align*}
Then we have from the fundamental theorem of calculus and \eqref{AE56} that
\begin{align*}
	&|Xu-Xv|=|V^{-1}(V(Xu))-V^{-1}(V(Xv))|\\
	&\leq\! Z\int_0^1
	\big\|\nabla_Y V^{-1}
	\big((1-\tau)V(Xv)+\tau V(Xu)\big)
	\big\|_{\mathrm{op}}d\tau\leq\!\frac2p\mathcal{B}^{(2-p)/(2p)}Z.
\end{align*}
This, combined with Young's inequality, shows that
\begin{align*}
	&\big|X\big(z_k^{2/p}\big)\big|^p=\!\left(\frac2p\right)^p
	z_k^{2-p}|Xu-Xv|^p\notag\\
	&\leq\!\left(\frac2p\right)^{2p}
	(Z^2)^{p/2}(z_k^2\mathcal{B})^{1-p/2}\leq\! C(p)(Z^2+z_k^2\mathcal{B}).
\end{align*}	
For $p=2$, we have $|Xz_k|=|Xu-Xv|=Z$ on $\{z_k>0\}$.\ For $p>2$, it suffices to consider the case $|Xu|\geq|Xv|$, since the other case follows by interchanging $Xu$ and $Xv$.\ By the triangle and reverse triangle inequalities, we obtain
\begin{align*}
	&|Xu|^{p/2-1}|Xu-Xv|
	=\big|V(Xu)-V(Xv)
	-\bigl(|Xu|^{p/2-1}-|Xv|^{p/2-1}\bigr)Xv\big|\\
	&\leq Z+\bigl(|Xu|^{p/2-1}
	-|Xv|^{p/2-1}\bigr)|Xv|\leq Z+|Xu|^{p/2}-|Xv|^{p/2}\leq2Z.
\end{align*}
Since $|Xu-Xv|\leq2|Xu|$ and $p>2$, it follows that
\begin{align*}
	|Xz_k|^p=\!|Xu-Xv|^{p-2}|Xu-Xv|^2\leq\!2^{p-2}
	\bigl(|Xu|^{p/2-1}|Xu-Xv|\bigr)^2
	\leq\!2^pZ^2.
\end{align*}
Consequently, letting $\Psi_{k}:=z_k^{\max\{2,p\}/p}$, we obtain that for every $p>1$,
	\begin{align}\label{AE60}
		|X\Psi_{k}|^p\leq\! C(p)\big(Z^2+z_k^2\mathcal{B}\big),
		\quad\text{on }\{z_k>0\}.
	\end{align}
	Since $X\Psi_{k}=X\varphi_1=X\varphi_2=0$ almost everywhere on $\{z_k=0\}$ and $\mathcal H_k\geq \mathcal{M} z_k^2/2$, it follows from \eqref{AE57}--\eqref{AE59} and \eqref{AE60} that for $a\leq t\leq a+h$,
	\begin{align*}
		\int_\Omega z^2_k(x,t)dx+\int_a^t\!\int_\Omega|X\Psi_{k}|^pdxd\tau\leq\! C \!\int_a^t\!\int_\Omega\psi z_k dxd\tau
		+CL^2\!\int_a^t\!\int_\Omega z_k^2 dxd\tau.
	\end{align*}
By Gronwall's inequality, we have
	\begin{align*}
		\sup_{t\in (a,a+h)}\int_\Omega z^2_k(x,t)dx\leq\! Ce^{CL^2h}
		\int_{\Omega\times (a,a+h)}\psi z_kdxdt\leq\! C\int_{\Omega\times (a,a+h)}\psi z_kdxdt,
	\end{align*}
	where we have used $h\leq h_0\leq1$.\ Substituting this estimate into the preceding energy inequality and using $0\leq z_k\leq2M$, we obtain from H\"older's inequality that
	\begin{align}\label{AE61}
		E_k:=&\sup_{t\in (a,a+h)}\int_\Omega z^2_k(x,t)dx+\int_{\Omega\times I}|X\Psi_{k}|^pdxdt\notag\\
		\leq&\, C\int_{\Omega\times(a,a+h)}\psi z_kdxdt\leq\! CM\mathcal Q_2|\Omega|^{1/q'}h^{s_{\ast}},
	\end{align}
	where $ s_{\ast}=1/s'=s/(s-1)$ and $\mathcal{Q}_{2}$ is defined by \eqref{AE05}.
	
	\noindent{\bf Step 2.}\ Recall that $\kappa=1/q'+p s_{\ast}/\theta$ as defined in \eqref{AE05}.\ Then we have
	\begin{align*}
		\kappa-1
		=\frac{ps_{\ast}}{\theta}-\frac1q
		=\frac1\theta\left(p-\frac ps-\frac{\theta}{q}\right)>0.
	\end{align*}
	Set
	\begin{align*}
		\gamma_{\ast}=2\kappa+(p-2)_+ s_{\ast},\quad
		j=\frac{2p}{\max\{2,p\}},\quad l=\frac{pq'\gamma_{\ast}}{\max\{2,p\}},\quad \vartheta=\frac{\max\{2,p\} s_{\ast}}{\gamma_{\ast}}.
	\end{align*}
	Since $\gamma_{\ast}>2$ and $\gamma_{\ast}-\max\{2,p\} s_{\ast}=2(\kappa-s_{\ast})= 2(\kappa-s_{\ast})=2(\kappa-1+1/s)>2/s>0$, we have $1<j<l$ and $0<\vartheta<1$.\ In light of $\max\{2,p\}=2+(p-2)_+$, we obtain
	\begin{align*}
		1-\vartheta
		&=\frac{\gamma_{\ast}-\max\{2,p\}s_{\ast}}
		{\gamma_{\ast}}
		=\frac{2(\kappa-s_{\ast})}{\gamma_{\ast}}>0.
	\end{align*}
	Consequently, we deduce
	\begin{align*}
		&\frac{1-\vartheta}{j}
		+\vartheta\left(\frac1p-\frac1\theta\right)
		=\!\frac{\max\{2,p\}}{p\gamma_{\ast}}
		\left(\kappa-s_{\ast}
		+s_{\ast}\left(1-\frac p\theta\right)\right)\\
		&=\!\frac{\max\{2,p\}}{p\gamma_{\ast}}
		\left(\kappa-\frac{ps_{\ast}}{\theta}\right)=\frac{\max\{2,p\}}{pq'\gamma_{\ast}}
		=\frac1l.
	\end{align*}
	Applying \eqref{AQ10} to $\Psi_{k}$ and raising the result to the power $p\gamma_{\ast}/\max\{2,p\}$, we deduce that for $a\leq t\leq a+h$,
	\begin{align*}
		\|z_k(\cdot,t)\|_{L^{q'\gamma_{\ast}}(\Omega)}^{\gamma_{\ast}}
		\leq\! C\left(\int_\Omega|X\Psi_{k}|^pdx\right)^{s_{\ast}}
		\bigg(\int_\Omega z_k^2dx\bigg)^{\kappa-s_{\ast}}
		+C\bigg(\int_\Omega z_k^2dx\bigg)^{\gamma_{\ast}/2}.
	\end{align*}
	Indeed, $\vartheta\gamma_{\ast}/\max\{2,p\}=s_{\ast}$ and $(1-\vartheta)\gamma_{\ast}/2=\kappa-s_{\ast}$.\ Taking the $L^{s'}$ norm and using $s_{\ast} s'=1$, we obtain
	\begin{align}\label{AE62}
		&\|z_k\|_{L^{s'\gamma_{\ast}}((a,a+h);L^{q'\gamma_{\ast}}(\Omega))}^{\gamma_{\ast}}\notag\\
		&\leq\! CE_k^{\kappa-s_{\ast}}
		\bigg(\int_{\Omega\times(a,a+h)}|X\Psi_{k}|^p\,dxdt\bigg)^{s_{\ast}}
		+Ch^{s_{\ast}} E_k^{\gamma_{\ast}/2}\leq\! C E_k^\kappa,
	\end{align}
	where we also utilized the fact that $\gamma_{\ast}/2-\kappa=(p-2)_+ s_{\ast}/2\geq0$, $h\leq1$, and $E_k$ is uniformly bounded by \eqref{AE61}. Denote \begin{align*}		
		Y(k)=\|\mathbf1_{\{u-v>k\}}\|_{L^{s'}((a,a+h);L^{q'}(\Omega))},
	\end{align*}
	where $\mathbf{1}_{\{u-v>k\}}$ denotes the indicator function of the superlevel set $\{u-v>k\}$. Based on the fact that $z_k=z_k\mathbf1_{\{u-v>k\}}$ and
	\begin{align*}
		\frac1{s'}
		=\frac1{s'\gamma_{\ast}}
		+\frac{\gamma_{\ast}-1}{s'\gamma_{\ast}},\quad \frac1{q'}
		=\frac1{q'\gamma_{\ast}}
		+\frac{\gamma_{\ast}-1}{q'\gamma_{\ast}},
	\end{align*}
	it follows from H\"older's inequality and \eqref{AE62} that
	\begin{align*}
		E_k
		&\leq\! C\int_{\Omega\times(a,a+h)}\psi z_k dxdt\leq\! C\mathcal Q_2
		\|z_k\|_{L^{s'}((a,a+h);L^{q'}(\Omega))}\\
		&\leq\! C\mathcal Q_2
		\|z_k\|_{L^{s'\gamma_{\ast}}
			((a,a+h);L^{q'\gamma_{\ast}}(\Omega))}
		\|\mathbf1_{\{u-v>k\}}\|_{L^{s'}((a,a+h);L^{q'}(\Omega))}
		^{1-1/\gamma_{\ast}}\notag\\
		&\leq\! C E_k^{\kappa/\gamma_{\ast}}
		Y(k)^{1-1/\gamma_{\ast}}.
	\end{align*}
	Since $\gamma_{\ast}-\kappa=\kappa+(p-2)_+ s_{\ast}>0$, we have
	\begin{align*}
		E_k\leq\! C Y(k)^{(\gamma_{\ast}-1)/(\gamma_{\ast}-\kappa)}.
	\end{align*}
	For $\tilde{k}>k$, the inequality $z_k\geq(\tilde{k}-k)\mathbf1_{\{u-v>\tilde{k}\}}$, together with \eqref{AE62}, shows that
	\begin{align}\label{AE65}
		&(\tilde{k}-k)^{\gamma_{\ast}}Y(\tilde{k})\leq\|z_k\|_{L^{s'\gamma_{\ast}}((a,a+h);L^{q'\gamma_{\ast}}(\Omega))}^{\gamma_{\ast}}\notag\\
		&\leq\! CE_k^\kappa\leq\! C_0Y(k)^{\frac{\kappa(\gamma_{\ast}-1)}{\gamma_{\ast}-\kappa}}=C_0Y(k)^{1+\epsilon_{\ast}},
	\end{align}
	where
	\begin{align*}
		\epsilon_{\ast}:=\frac{\gamma_{\ast}(\kappa-1)}{\gamma_{\ast}-\kappa}
		=\frac{\gamma_{\ast}(\kappa-1)}{\kappa+(p-2)_+ s_{\ast}}>0.
	\end{align*}
	
	Recalling $s_{\ast}=1/s'$, we define
	\begin{align*}
		\lambda_{\ast}:=\frac{p s_{\ast}-\theta/q}{p+(p-2)_+\theta/q}.
	\end{align*}
	Then we have $\gamma=\min\{1/2,\lambda_{\ast}\}.$ By \eqref{AQ03}, it follows that
	\begin{align*}
		0<\lambda_{\ast}
		=\frac{ps_{\ast}-\theta/q}{p+(p-2)_+\theta/q}
		\leq s_{\ast}-\frac{\theta}{pq}
		<s_{\ast}.
	\end{align*}
	Set $k_0=\mathfrak G\sqrt h+h^{\lambda_{\ast}}$, where $\mathfrak{G}$ is given by \eqref{AE51}.\ Observe from \eqref{AE27} that $v=U_+\geq w$, where $w$ is the solution of \eqref{AQ17}.\ Then for each $t\in\! (a,a+h)$, we have
	\begin{align*}
		\{u-v>k_0\}
		\subset\big\{\bigl(|u-w|-\mathfrak G\sqrt{t-a}\bigr)_+
		>h^{\lambda_{\ast}}\big\},
	\end{align*}
	which, in  combination with Chebyshev's inequality and Proposition \ref{prop:comparison}, leads to that
	\begin{align*}
		|\{u(\cdot,t)-v(\cdot,t)>k_0\}|\leq\! Ch^{-q\lambda_{\ast}}
		(t-a)^{qs_{\ast}}\mathcal Q_2^q
		\leq\! Ch^{q(s_{\ast}-\lambda_{\ast})}.
	\end{align*}
	This, combined with $1/s'=s_{\ast}$ and $q/q'=q-1$, reads that
	\begin{align*}
		Y(k_0)&=\bigg(\int_a^{a+h}
		|\{u(\cdot,t)-v(\cdot,t)>k_0\}|^{s'/q'}dt\bigg)^{1/s'}\notag\\
		&\leq\! C\bigg(\int_a^{a+h}
		h^{q(s_{\ast}-\lambda_{\ast})s'/q'}dt\bigg)^{1/s'}\leq\! Ch^{1/s'+q(s_{\ast}-\lambda_{\ast})/q'}=\!Ch^{qs_{\ast}-(q-1)\lambda_{\ast}}.
	\end{align*}	
	If $Y(k_0)=0$, then $u-v\leq k_0$ a.e.\ in $\Omega\times(a,a+h)$.\ Otherwise, denote
	\begin{align}\label{AE66}
		C_{\ast}=2^{1+1/\epsilon_{\ast}}C_0^{1/\gamma_{\ast}}
		Y(k_0)^{\epsilon_{\ast}/\gamma_{\ast}},\quad
		k_i=k_0+C_{\ast}(1-2^{-i}),\quad i\geq0,
	\end{align}
	where $C_{0}$ is given by \eqref{AE65}. We claim that
	\begin{align*}
		Y(k_i)\leq Y(k_0)2^{-i\gamma_{\ast}/\epsilon_{\ast}},
		\quad i\geq0.
	\end{align*}
	The claim is immediate for $i=0$.\ Assuming that it holds for some $i\geq0$, we obtain from \eqref{AE65} and \eqref{AE66} that
	\begin{align*}
		&Y(k_{i+1})\leq\! C_0
		\Big(\frac{2^{i+1}}{C_{\ast}}\Big)^{\gamma_{\ast}}
		Y(k_i)^{1+\epsilon_{\ast}}\notag\\
		&\leq\!\frac{C_0 2^{(i+1)\gamma_{\ast}}}
		{C_{\ast}^{\gamma_{\ast}}}
		Y(k_0)^{1+\epsilon_{\ast}}
		2^{-i\gamma_{\ast}(1+\epsilon_{\ast})/\epsilon_{\ast}}=Y(k_0)2^{-(i+1)\gamma_{\ast}/\epsilon_{\ast}}.
	\end{align*}
	This proves the claim by induction. Hence we have
	\begin{align*}
		0\leq\! Y(k_0+C_{\ast})
		\leq\! Y(k_i)
		\leq\! Y(k_0)2^{-i\gamma_{\ast}/\epsilon_{\ast}}
		\longrightarrow0,
		\quad\text{as }i\to\infty.
	\end{align*}
	In either case, we conclude that
	\begin{align*}
		&\|(u-v)_+\|_{L^\infty(\Omega\times(a,a+h))}
		\leq\! k_0+C Y(k_0)^{\epsilon_{\ast}/\gamma_{\ast}}\notag\\
		&\leq\!\mathfrak G\sqrt h+h^{\lambda_{\ast}}+
		Ch^{\frac{(\kappa-1)(q s_{\ast}-(q-1)\lambda_{\ast})}{\kappa+(p-2)_+ s_{\ast}}}\leq\! \mathfrak G\sqrt h+Ch^{\lambda_{\ast}},
	\end{align*}
	where we have used the fact that
	\begin{align*}
		\frac{q s_{\ast}(\kappa-1)}
		{\kappa+(p-2)_+ s_{\ast}+(q-1)(\kappa-1)}
		&=\frac{q s_{\ast}(p s_{\ast}/\theta-1/q)}
		{pq s_{\ast}/\theta+(p-2)_+ s_{\ast}}
		=\frac{p s_{\ast}-\theta/q}{p+(p-2)_+\theta/q}=\lambda_{\ast}.
	\end{align*}
	
Observe that $\mathcal L(-u)=-b_u$, $\mathcal L(-w)=0$, and
	\begin{align*}
\mathcal L(-U_-)\geq L|X(-U_-)|^{p/2},\quad|-b_u|\leq\psi+L|X(-u)|^{p/2}.
	\end{align*}
	Applying the same argument to $(-u,-w,-U_-)$, we obtain
	\begin{align*}
		\|(U_--u)_+\|_{L^\infty(\Omega\times(a,a+h))}\leq\!\mathfrak G\sqrt h+Ch^{\lambda_{\ast}}.
	\end{align*}
In light of $0\leq U_+-w=w-U_-\leq\mathfrak G\sqrt h$, we obtain
	\begin{align}\label{AE67}
		|u-w|&\leq\!\mathfrak G\sqrt h+\max\{(u-U_+)_+,(U_--u)_+\}\notag\\
		&\leq\!2\mathfrak G\sqrt h+Ch^{\lambda_{\ast}}\leq\! \overline{C}h^\gamma,\quad\text{a.e.\ in }\Omega\times(a,a+h),
	\end{align}
	where we have used $\gamma=\min\{1/2,\lambda_{\ast}\}$.\ Since $u-w\in C([a,a+h];L^2(\Omega))$ and the map $r\longmapsto(|r|-\overline{C}h^\gamma)_+$ is Lipschitz continuous, the function
	\begin{align*}
		t\longmapsto
		\big\|\big(|u(\cdot,t)-w(\cdot,t)|-\overline{C}h^\gamma\big)_+
		\big\|_{L^2(\Omega)}
	\end{align*}
	is continuous on $[a,a+h]$.\ This, in combination with \eqref{AE67}, shows that \eqref{AE68} holds.

\end{proof}

\section{H\"{o}lder estimates and counterexamples to higher regularity}\label{SEC006}
For any ball $B\subset\mathbb H^n$ and $v\in L^\infty(B)$, we denote the essential oscillation of $v$ over $B$ by
\begin{align*}
	\operatorname*{ess\,osc}_{B}v
	:=\operatorname*{ess\,sup}_{B}v
	-\operatorname*{ess\,inf}_{B}v.
\end{align*}
Before proving the space--time H\"older continuity asserted in Theorem~\ref{thm01}, we recall an interior horizontal gradient bound and the resulting decay of oscillation for solutions of the subelliptic $p$-Poisson equation.\ A combination of \cite[Theorem~64, (211)]{MS2024} and the Caccioppoli inequality gives the following results.
\begin{lemma}\label{lem:ell-osc}
	Set $1<p<\infty$ and $n\geq1$.\ For $x_0\in\mathbb{H}^n$ and $R>0$, let
	$v\in HW^{1,p}(B_R(x_{0}))\cap L^\infty(B_R(x_{0}))$ be a weak solution of
	\begin{align*}
		-\Div\! A_p(Xv)=f\quad\text{in }B_R(x_{0}),
		\quad f\in L^\infty(B_R(x_{0})).
	\end{align*}
	Then we have
	\begin{equation*}
		R\|Xv\|_{L^\infty(B_{R/2}(x_{0}))}
		\leq\! C\Big(
		\operatorname*{ess\,osc}_{B_R(x_{0})}v+\big(R^p\|f\|_{L^\infty(B_R(x_{0}))}\big)^{1/(p-1)}\Big).
	\end{equation*}
	In particular, for every $0<r\leq R/2$,
	\begin{equation}\label{AQ29}
		\operatorname*{ess\,osc}_{B_r(x_{0})}v
		\leq\! C\frac rR\Big(
		\operatorname*{ess\,osc}_{B_R(x_{0})}v+\big(R^p\|f\|_{L^\infty(B_R(x_{0}))}\big)^{1/(p-1)}\Big),
	\end{equation}
	where $C=C(n,p)$.
\end{lemma}

With Theorem \ref{prop:lq-time} and Lemma \ref{lem:ell-osc} at hand, we are now ready to give the proof of Theorem \ref{thm01}.

\begin{proof}[The proof of Theorem \ref{thm01}]
\noindent{\bf Step 1.}\ Fix $K\Subset\Omega$ and $0<\delta<T$, and set
	\begin{align*}
		R_*=\min\Big\{1,\frac12\operatorname{dist}_H(K,\partial\Omega),
		\delta^{1/p},h_0^{1/p}\Big\},
	\end{align*}
	where $h_{0}$ is defined by \eqref{AE26}.\ For $x\in K$, $t\in[\delta,T]$ and $0<2r\le R\le R_*$, let $w$ solve \eqref{AQ17} with $a=t-R^p$.\ Since $a\ge0$ and $R^p\le h_0$, it follows from \eqref{AE68} with $h=R^p$ that
	\begin{align}\label{AE69}
		\|u(\cdot,t)-w(\cdot,t)\|_{L^\infty(\Omega)}\leq\! C R^{p\gamma},
	\end{align}
	where $\gamma$ is given in \eqref{W01}.\ From \eqref{AQ19}, we obtain that for a.e.\ $\tau\in(t-R^p/2,t)$,
	\begin{align*}
		-\Div\! A_p(Xw(\cdot,\tau))=-\partial_\tau w(\cdot,\tau)
		\quad\text{in }B_R(x),\quad
		R^p\|\partial_\tau w(\cdot,\tau)\|_{L^\infty(\Omega)}\leq\! CM,
	\end{align*}
	where $M$ is defined by \eqref{AE52}.\ Since $|w|\leq M$, we have from \eqref{AQ29} that
	\begin{align*}
		\operatorname*{ess\,osc}_{B_r(x)}w(\cdot,\tau)
		\leq\! C\frac rR\bigl(M+M^{1/(p-1)}\bigr).
	\end{align*}
	This, together with \eqref{AE69}, reads that
	\begin{equation}\label{AQ30}
		\operatorname*{ess\,osc}_{B_r(x)}u(\cdot,t)
		\le \operatorname*{ess\,osc}_{B_r(x)}w(\cdot,t)
		+2\|u(\cdot,t)-w(\cdot,t)\|_{L^\infty(\Omega)}
		\leq\! C\!\left(\frac rR+R^{p\gamma}\right).
	\end{equation}
	For $0<2r\le R_*$, take $R=R_*(2r/R_*)^{1-\alpha}$, where $\alpha$ is defined in \eqref{AQ07}.\ Hence we have $2r\le R\le R_*$.\ Observe from \eqref{AQ07} that
	\begin{align*}
		\frac rR=\frac12\Big(\frac{2r}{R_*}\Big)^\alpha,\quad
		R^{p\gamma}=R_*^{p\gamma}\Big(\frac{2r}{R_*}\Big)^\alpha.
	\end{align*}
	Inserting this into \eqref{AQ30}, we obtain
	\begin{equation}\label{AQ31}
		\operatorname*{ess\,osc}_{B_r(x)}u(\cdot,t)
		\leq\! C\Big(\frac r{R_*}\Big)^\alpha,
		\quad\text{for }0<r\le R_*/2.
	\end{equation}
	For $x,y\in K$ with $0<r=d_H(x,y)\leq R_*/4$, since $x,y\in B_{2r}(x)$, it follows from \eqref{AQ31} that
	\begin{equation}\label{AQ32}
		|u(x,t)-u(y,t)|
		\leq\! \operatorname*{ess\,osc}_{B_{2r}(x)}u(\cdot,t)
		\leq\! C\Big(\frac r{R_*}\Big)^\alpha.
	\end{equation}
	For $r>R_*/4$, the same estimate follows from
	\begin{align*}
		|u(x,t)-u(y,t)|
		\leq\! 2M\leq\! 2M\Big(\frac{4r}{R_*}\Big)^\alpha.
	\end{align*}
This, combined with \eqref{AQ32}, shows that
\begin{align}\label{AE98}
\sup_{t\in[\delta,T]}|u(x,t)-u(y,t)|\leq\! Cd_H(x,y)^{\alpha}.	
\end{align}	
	
	\noindent{\bf Step 2.}\ For any $\delta\leq t<\tilde t\leq T$, let
\begin{align*}
	\tilde{r}=\tilde t-t,\quad h_{\ast}=\min\{\delta,h_0/2\},
\end{align*}
where $h_0$ is defined in \eqref{AE26}.\ On one hand, if $0<\tilde{r}\leq h_{\ast}$, for any $\tilde{h}\in[\tilde{r},h_{\ast}]$, let $w$ solve \eqref{AQ17}
with initial time $a=t-\tilde{h}$. Then
\begin{align*}
	a=t-\tilde{h}\geq t-\delta\geq0,\quad \tilde{h}=t-a<\tilde t-a=\tilde{h}+\tilde{r}\leq2\tilde{h}\leq h_0.
\end{align*}
In particular, $t,\tilde t\in[a+\tilde{h},\min\{a+2\tilde{h},T\}].$ Applying \eqref{AE68} on $[a,\tilde t]$ and using \eqref{AQ20}, we obtain	
\begin{align*}
	&\|u(\cdot,\tilde t)-u(\cdot,t)\|_{L^\infty(K)}\leq\! 2\sup_{a\leq\tau\leq\tilde t}
	\|u(\cdot,\tau)-w(\cdot,\tau)\|_{L^\infty(K)}
	+\|w(\cdot,\tilde t)-w(\cdot,t)\|_{L^\infty(K)}\\
	&\leq\! C\Big((\tilde{h}+\tilde{r})^\gamma+\frac{\tilde{r}}{\tilde{h}}\Big)\leq\! C\Big(\tilde{h}^\gamma+\frac{\tilde{r}}{\tilde{h}}\Big).
\end{align*}
For $0<\tilde{r}\leq h_\ast$, choose $\tilde{h}=h_\ast(\tilde{r}/h_\ast)^{1/(1+\gamma)}$.\ Note that
\begin{align*}
	\tilde{r}\leq \tilde{h}\leq h_\ast,\quad
	\tilde{h}^\gamma=\!h_\ast^\gamma\Big(\frac{\tilde{r}}{h_\ast}\Big)^{\gamma/(1+\gamma)}
	\leq\!\Big(\frac{\tilde{r}}{h_\ast}\Big)^{\gamma/(1+\gamma)}
	=\frac{\tilde{r}}{\tilde{h}}.
\end{align*}
Then we have
\begin{align*}
	&\|u(\cdot,\tilde t)-u(\cdot,t)\|_{L^\infty(K)}\leq\! \Big(\frac{\tilde{r}}{h_\ast}\Big)^{\gamma/(1+\gamma)}.
\end{align*}
On the other hand, for $\tilde{r}>h_\ast$, we directly obtain
\begin{align*}
	\|u(\cdot,\tilde t)-u(\cdot,t)\|_{L^\infty(K)}
	\leq\! 2M\leq\! 2M\Big(\frac{\tilde{r}}{h_\ast}\Big)^{\gamma/(1+\gamma)}.
\end{align*}
In either case, we have from $h_\ast\geq\min\{1,\delta\}/[32(1+M)^2]$ that for every $x\in K$ and $t,\tilde{t}\in[\delta,T]$, 
	\begin{equation}\label{AQ33}
		\begin{aligned}
			|u(x,t)-u(x,\tilde{t})|\leq\! C\bigg(
			\frac{|t-\tilde{t}|}{\min\{1,\delta\}}
			\bigg)^\beta.
		\end{aligned}
	\end{equation}
Combining \eqref{AE98} and \eqref{AQ33} with the triangle inequality, we complete the proof of Theorem \ref{thm01}.

\end{proof}

We next present the proof of Proposition \ref{prop:holder-upper}.
\begin{proof}[Proof of Proposition \ref{prop:holder-upper}]
We first fix some notations.\ Choose $R>0$ such that $K=\overline{B_R(0)}\Subset\Omega$, where $B_R(0)=\{x\in\HH^n:d_H(x,0)<R\}$.\ For $x=(x_{1},...,x_{2n},x_{2n+1})$ and $r>0$, denote the group dilation by $\delta_{r}x=(rx_{1},...,rx_{2n},r^{2}x_{2n+1}).$

\noindent{\bf Step 1.}\ \emph{A smooth profile with bounded horizontal $p$-Laplacian.}\ Choose an integer $m>\max\{1,1/(p-1)\}$ and $0\leq\omega\in C_0^\infty((1/4,1/2))$ with $\int_{\mathbb R}\omega(r)^mdr=1$.\ Denote
	\begin{align*}
	\xi=(x_1+1,x_2,\ldots,x_{2n}),\quad
	\Lambda=x_{2n+1}-\tfrac12x_{n+1},\quad
	\mathcal R(x)=(|\xi|^2-1)^2+\Lambda^2.
	\end{align*}
Define the linear map $\mathcal{J}:\mathbb R^{2n}\to\mathbb R^{2n}$ by
\begin{align*}
	\mathcal{J}\xi=(\xi_{n+1},\ldots,\xi_{2n},
	-\xi_1,\ldots,-\xi_n).
\end{align*}
A direct calculation gives that
\begin{align*}
	X_i\Lambda
	&=\frac{x_{i+n}}2=\frac{\xi_{i+n}}2,\quad
	X_{i+n}\Lambda
	=-\frac{x_i+\delta_{i1}}2
	=-\frac{\xi_i}2,
	\quad i=1,\ldots,n,
\end{align*}
where $\delta_{ij}$ denotes the Kronecker delta, which equals $1$ if $i=j$ and $0$ otherwise.\ Consequently, we obtain
\begin{align*}
	X\Lambda=\frac12\mathcal{J}\xi,\quad X(|\xi|^2)=2\xi,\quad
	X\mathcal R=4(|\xi|^2-1)\xi+\Lambda \mathcal{J}\xi.
\end{align*}
Since $\xi\cdot \mathcal{J}\xi=0$ and $|\mathcal{J}\xi|=|\xi|$, we obtain that on $\{1/4\leq\mathcal R\leq1/2\}$,
\begin{align}\label{AE90}
	|X\mathcal R|^2=|\xi|^2\bigl(16(|\xi|^2-1)^2+\Lambda^2\bigr)\geq|\xi|^2\mathcal R\geq\frac14\Big(1-\frac1{\sqrt2}\Big)>0,
\end{align}
where we have used
\begin{align*}
	(|\xi|^2-1)^2\leq\mathcal R\leq\frac12
	\quad\Longrightarrow\quad
	|\xi|^2\geq1-\frac1{\sqrt2}.
\end{align*}
Since $\mathcal R\in C^\infty(\HH^n)$,
$\mathcal R(0)=0$ and $\mathcal R(x)\to\infty$
as $|x|\to\infty$, the function
\begin{align*}
	\zeta_0(x):=\int_{\mathcal R(x)}^\infty
	\omega(r)^m\,dr
\end{align*}
belongs to $C_0^\infty(\HH^n)$ and satisfies
\begin{align*}
	0\leq\zeta_0\leq1,\quad
	\zeta_0=1\quad\text{on }\{\mathcal R\leq1/4\},
	\quad
	\zeta_0=0\quad\text{on }\{\mathcal R\geq1/2\}.
\end{align*}
Note that
\begin{align*}
	X\zeta_0=-\omega(\mathcal R)^m X\mathcal R,\quad
	A_p(X\zeta_0)=-\omega(\mathcal R)^{m(p-1)}
	A_p(X\mathcal R).
\end{align*}
Since $m(p-1)>1$, we have
\begin{align*}
	\omega(\mathcal R)^{m(p-1)}\in C_0^1(\HH^n),\quad
	\operatorname{supp}(\omega(\mathcal R))\Subset\{1/4<\mathcal R<1/2\}.
\end{align*}
Moreover, it follows from \eqref{AE90} that
\begin{align*}
	A_p(X\mathcal R)
	\in C^\infty\big(
	\{1/4<\mathcal R<1/2\};\mathbb R^{2n}\big).
\end{align*}
Consequently, for every $1<p<\infty$, we obtain
\begin{align*}
	A_p(X\zeta_0)\in C_0^1(\HH^n;\mathbb R^{2n}),\quad \Div\! A_p(X\zeta_0)\in C_0(\HH^n)\subset L^\infty(\HH^n).
\end{align*}
For $a>0$, define $\zeta(x)=\zeta_0(\delta_{1/a}x)$.\ Due to the fact that
\begin{align*}
\begin{cases}	
	\supp\zeta=\delta_a(\supp\zeta_0),\quad X\zeta(x)=a^{-1}(X\zeta_0)(\delta_{1/a}x),\\
	\Div\! A_p(X\zeta)(x)=a^{-p}\bigl(\Div\! A_p(X\zeta_0)\bigr)(\delta_{1/a}x),
\end{cases}	
\end{align*}
we may choose $a>0$ sufficiently small such that
\begin{equation}\label{AQ52}
	\supp\zeta\Subset B_{R/2}(0),\quad
	\zeta(0)=1,\quad
	\Div\! A_p(X\zeta)\in L^\infty(\HH^n).
\end{equation}	
	
\noindent{\bf Step 2.}\ \emph{Construction of the energy solution.}\ Denote $h=t-1/2$ for $t\in(1/2,1]$. Recalling that $0<\beta_0<1$ by \eqref{AE92}, we define
\begin{equation}\label{AQ53}
	\nu=\frac{1+(p-2)\beta_0}{p}
	=\frac{1-\beta_0+(p-1)\beta_0}{p}>0,
	\quad
	\mathfrak{S}(h)=\log(e/h).
\end{equation}
Consider the function
\begin{equation}\label{AQ55}
	u(x,t)=
	\begin{cases}
		0,&0\leq t\leq 1/2,\\[1.5pt]
		\displaystyle
		\frac{h^{\beta_0}}{\mathfrak{S}(h)^m}
		\zeta(\delta_{h^{-\nu}}x),
		&1/2<t\leq1.
	\end{cases}
\end{equation}
Write
\begin{align*}
	y=\delta_{h^{-\nu}}x
	=(h^{-\nu}x_1,\ldots,h^{-\nu}x_{2n},
	h^{-2\nu}x_{2n+1}).
\end{align*}
Direct differentiation gives that
\begin{align*}
	\partial_t y_i
	&=-\frac{\nu}{h}y_i,
	\quad i=1,\ldots,2n,\quad
	\partial_t y_{2n+1}=-\frac{2\nu}{h}y_{2n+1},
\end{align*}
and
\begin{align}\label{AE95}	
	\partial_t\bigg(
	\frac{h^{\beta_0}}{\mathfrak{S}(h)^m}\bigg)=\frac{h^{\beta_0-1}}{\mathfrak{S}(h)^m}
	\left(\beta_0+\frac{m}{\mathfrak{S}(h)}\right),\quad Xu
	=\frac{h^{\beta_0-\nu}}{\mathfrak{S}(h)^m}
	X\zeta(y).
\end{align}
Then we obtain
\begin{equation}\label{AQ56}
		\partial_tu
		=\frac{h^{\beta_0-1}}{\mathfrak{S}(h)^m}
		\bigg[
		\left(\beta_0+\frac{m}{\mathfrak{S}(h)}\right)
		\zeta(y)-\nu\sum_{i=1}^{2n}
		y_i\partial_{y_i}\zeta(y)
		-2\nu y_{2n+1}\partial_{y_{2n+1}}\zeta(y)
		\bigg],
\end{equation}
and
\begin{align}\label{AE93}		
		\Div\! A_p(Xu)=\!\frac{h^{\beta_0-1}}
		{\mathfrak{S}(h)^{m(p-1)}}\Div\! A_p(X\zeta)(y),
	\end{align}
where the last equality follows from \eqref{AQ53}, since
\begin{align*}
	(p-1)(\beta_0-\nu)-\nu=(p-1)\beta_0-p\nu=(p-1)\beta_0-1-(p-2)\beta_0
	=\beta_0-1.
\end{align*}
In view of the fact that
\begin{align*}
	\frac p2(\beta_0-\nu)
	=\frac12\bigl[p\beta_0-1-(p-2)\beta_0\bigr]
	=\beta_0-\frac12,
\end{align*}
we have from \eqref{AE95} that
\begin{align*}
	|Xu|^{p/2}
	=\frac{h^{\beta_0-1/2}}
	{\mathfrak{S}(h)^{mp/2}}
	|X\zeta(y)|^{p/2}.
\end{align*}

We now define
\begin{align*}
	f(x,t)=
	\begin{cases}
		0,&0\leq t\leq 1/2,\\[1pt]
		\partial_tu-\Div\! A_p(Xu)-L|Xu|^{p/2},
		&1/2<t\leq1.
	\end{cases}
\end{align*}
For every $1\leq r<\infty$ and every $F\in L^r(\HH^n)$ supported in $B_{R/2}(0)$, it follows from the change of variables $y=\delta_{h^{-\nu}}x$ that
\begin{align}\label{AE96}
	\int_\Omega |F(\delta_{h^{-\nu}}x)|^r dx=h^{\theta\nu}
	\int_{\delta_{h^{-\nu}}(\Omega)}|F(y)|^rdy=h^{\theta\nu}
	\int_{\HH^n}|F(y)|^rdy,
\end{align}
where we have used
\begin{align*}
	\delta_{h^\nu}(\supp F)
	\subset B_{h^\nu R/2}(0)
	\subset B_{R/2}(0)\Subset\Omega.
\end{align*}
Taking $r=q$ and observing from \eqref{AQ39} and \eqref{AQ53} that
\begin{align*}
	&\beta_0-1+\frac{\theta\nu}{q}=\beta_0-1
	+\frac{\theta}{pq}\bigl(1+(p-2)\beta_0\bigr)\\
	&=\frac1p\left[
	\left(p+(p-2)\frac{\theta}{q}\right)\beta_0
	+\frac{\theta}{q}\right]-1=s_\ast-1=-\frac1s,
\end{align*}
we deduce from \eqref{AQ52}, \eqref{AE95}--\eqref{AQ56} and \eqref{AE93}--\eqref{AE96} that
\begin{align*}
	\|f(\cdot,1/2+h)\|_{L^q(\Omega)}&\leq\!
	\|\partial_tu(\cdot,1/2+h)\|_{L^q(\Omega)}
	+\|\Div\! A_p(Xu)(\cdot,1/2+h)\|_{L^q(\Omega)}\\
	&\quad+L\big\||Xu(\cdot,1/2+h)|^{p/2}
	\big\|_{L^q(\Omega)}\\
	&\leq\! C h^{\beta_0-1+\theta\nu/q}
	\bigg(
	\frac1{\mathfrak{S}(h)^m}
	+\frac1{\mathfrak{S}(h)^{m(p-1)}}
	+\frac{\sqrt h}{\mathfrak{S}(h)^{mp/2}}
	\bigg)\\
	&\leq\!\frac{Ch^{-1/s}}
	{\mathfrak{S}(h)^{m\min\{1,p-1\}}},
\end{align*}
where in the last inequality we used the fact that
\begin{align*}
	0<h\leq1/2,\quad
	\mathfrak{S}(h)\geq1,\quad
	\frac p2\geq\min\{1,p-1\}.
\end{align*}
By the choice of $m$ in Step~1, we have $ms\min\{1,p-1\}>1$.\ Then we have from the substitution $r=\log(e/h)$ that
	\begin{align*}
		\int_0^1\|f(\cdot,t)\|_{L^q(\Omega)}^sdt
		&\leq\! C\int_0^{1/2}
		\frac{dh}
		{h\,\mathfrak{S}(h)^{ms\min\{1,p-1\}}}\\
		&=\!C\int_{\log(2e)}^\infty
		r^{-ms\min\{1,p-1\}}dr<\!\infty.
	\end{align*}
This implies that for $(x,t,z,P)\in\Omega_T\times\mathbb R\times\mathbb R^{2n}$, $b(x,t,z,P):=f(x,t)+L|P|^{p/2}$ is a Carath\'eodory function satisfying
\begin{align*}
	|b(x,t,z,P)|\leq\!\psi(x,t)+L|P|^{p/2},\quad\psi=|f|\in L^s((0,1);L^q(\Omega)).
\end{align*}

It remains to verify that $u$ is an energy weak solution of \eqref{AQ38}.\ From \eqref{AQ52} and \eqref{AQ55}, we obtain
\begin{align*}
	&\supp u(\cdot,1/2+h)
	=\delta_{h^\nu}(\supp\zeta)
	\Subset B_{R/2}(0)\Subset\Omega,\\
	&\|u(\cdot,1/2+h)\|_{L^\infty(\Omega)}
	=\frac{h^{\beta_0}}{\mathfrak{S}(h)^m}
	\longrightarrow0,
	\quad\text{as }h\rightarrow0.
\end{align*}
In particular,
\begin{align*}
	u\in C(\overline{\Omega}\times[0,1])
	\cap L^\infty(\Omega\times(0,1)),
	\quad 0\leq u\leq1.
\end{align*}
Since \eqref{AQ53} gives $p(\beta_0-\nu)=p\beta_0-1-(p-2)\beta_0=2\beta_0-1$, we have from \eqref{AE96} that
\begin{align*}
	&\int_{\Omega\times(0,1)}|Xu|^pdxdt
	=\int_0^{1/2}
	\frac{h^{p(\beta_0-\nu)}}{\mathfrak{S}(h)^{mp}}
	\int_\Omega
	|X\zeta(\delta_{h^{-\nu}}x)|^pdxdh\\
	&=\|X\zeta\|_{L^p(\HH^n)}^p
	\int_0^{1/2}
	\frac{h^{p(\beta_0-\nu)+\theta\nu}}
	{\mathfrak{S}(h)^{mp}}dh=\|X\zeta\|_{L^p(\HH^n)}^p
	\int_0^{1/2}
	\frac{h^{2\beta_0-1+\theta\nu}}
	{\mathfrak{S}(h)^{mp}}dh<\infty.
\end{align*}
Furthermore, by \eqref{AQ52} and \eqref{AQ56}--\eqref{AE93}, we deduce
\begin{align*}
	&\int_{t_0}^1
	\bigl(
	\|\partial_tu(\cdot,t)\|_{L^\infty(\Omega)}
	+\|\Div\! A_p(Xu)(\cdot,t)\|_{L^\infty(\Omega)}
	\bigr)dt\\
	&\leq\! C\int_0^{1/2}
	h^{\beta_0-1}
	\big(\mathfrak{S}(h)^{-m}
	+\mathfrak{S}(h)^{-m(p-1)}
	\big)dh\leq\! C\int_0^{1/2}h^{\beta_0-1}\,dh
	=\frac{C}{2^{\beta_0}\beta_0}<\infty.
\end{align*}
A direct computation shows that
\begin{align*}
	&u\in W^{1,1}((0,1);L^2(\Omega))
	\cap L^p((0,1);HW^{1,p}_0(\Omega)),\\
	&\partial_tu,\, \Div\! A_p(Xu)\in L^1((0,1);L^\infty(\Omega)),\quad u(\cdot,0)=0\quad\text{in }L^2(\Omega).
\end{align*}
For every $0\leq t_1<t_2\leq1$ and $\varphi\in W^{1,1}((0,1);L^2(\Omega))\cap L^p((0,1);HW^{1,p}(\Omega))$, it follows from integration by parts that
\begin{align*}
	&\left.\int_\Omega
	u(x,t)\varphi(x,t)dx
	\right|_{t=t_1}^{t=t_2}+\int_{t_1}^{t_2}\int_\Omega
	\bigl(A_p(Xu)\cdot X\varphi
	-u\partial_t\varphi\bigr)dxdt\\
	&=\int_{t_1}^{t_2}\int_\Omega
	\bigl(\partial_tu-\Div\! A_p(Xu)\bigr)
	\varphi dxdt=\int_{t_1}^{t_2}\int_\Omega
	\bigl(f+L|Xu|^{p/2}\bigr)\varphi dxdt\\
	&=\int_{t_1}^{t_2}\int_\Omega
	b(x,t,u,Xu)\varphi dxdt.
\end{align*}
Since both $u$ and $A_p(Xu)$ vanish near the lateral boundary, $u$ satisfies both homogeneous boundary conditions in \eqref{AQ38}.

\noindent{\bf Step 3.}\ \emph{Failure of higher spatial and temporal H\"older estimates.}\ Fix $y_0\in K\setminus\overline{B_{R/2}(0)}$ and set $x_h=\delta_{h^\nu}y_0$.\ By \eqref{AQ52} and \eqref{AQ55}, we have
\begin{align*}
	&d_H(x_h,0)
	=h^\nu d_H(y_0,0)
	\longrightarrow0,
	\quad\text{as }h\rightarrow0,\\
	&u(x_h,1/2+h)=\frac{h^{\beta_0}}{\mathfrak{S}(h)^m}
	\zeta(\delta_{h^{-\nu}}x_h)=\frac{h^{\beta_0}}{\mathfrak{S}(h)^m}
	\zeta(y_0)=0,\\
	&u(0,1/2+h)=\frac{h^{\beta_0}}{\mathfrak{S}(h)^m},\quad u(0,1/2)=0.
\end{align*}
Observe from \eqref{AQ39} and \eqref{AQ53} that
\begin{align*}
	\nu
	&=\frac{1+(p-2)\beta_0}{p}=\frac1p\left(
	1+(p-2)
	\frac{ps_\ast-\theta/q}
	{p+(p-2)\theta/q}
	\right)=\frac{1+(p-2)s_\ast}
	{p+(p-2)\theta/q}
	=\frac{\beta_0}{\alpha_0}.
\end{align*}
Consequently, for every $\tilde{\alpha}>\alpha_0$, we deduce
\begin{align*}
	\frac{|u(0,1/2+h)-u(x_h,1/2+h)|}
	{d_H(0,x_h)^{\tilde{\alpha}}}
	=\frac{h^{\beta_0-\nu\tilde{\alpha}}}
	{d_H(0,y_0)^{\tilde{\alpha}}\mathfrak{S}(h)^m}=\frac{h^{-\nu(\tilde{\alpha}-\alpha_0)}}
	{d_H(0,y_0)^{\tilde{\alpha}}\mathfrak{S}(h)^m}
	\longrightarrow\infty,
\end{align*}
as $h\rightarrow0$.\ Similarly, for every $\tilde{\beta}>\beta_0$, we have
\begin{align*}
	\frac{|u(0,1/2+h)-u(0,1/2)|}{h^{\tilde{\beta}}}=\frac{h^{-(\tilde{\beta}-\beta_0)}}{\mathfrak{S}(h)^m}
	\longrightarrow\infty,\quad\text{as }h\rightarrow0.
\end{align*}
Since both $(x_h,1/2+h)$ and $(0,1/2+h)$ converge to $(0,1/2)$ as $h\rightarrow0$, the assertions in \eqref{AQ50} and \eqref{AQ51} hold.

\end{proof}

\appendix
\section{Existence of weak solutions}\label{sec:exist}

\begin{proof}[The proof of existence of weak solutions to problem \eqref{AQ01}]
	\noindent{\bf Step 1.}\ We first establish the existence and uniqueness of energy solutions to the following initial-boundary value problem with a prescribed source $G\in L^\infty(\Omega_T)$:
	\begin{align*}
		\begin{cases}
			\partial_tu_G-\Div\! A_p(Xu_G)=G,
			&\text{in }\Omega_T,\\
			u_G=g\;\,\text{or}\;\,A_p(Xu_G)\cdot\nu_H=0,
			&\text{on }\partial\Omega\times(0,T),\\
			u_G(\cdot,0)=\phi,
			&\text{in }\Omega.
		\end{cases}
	\end{align*}
	Write
	\begin{align*}
		\mathcal A=
		\begin{cases}
			g+HW^{1,p}_0(\Omega),
			&\text{for the Dirichlet case},\\
			HW^{1,p}(\Omega),
			&\text{for the homogeneous Neumann case}.
		\end{cases}
	\end{align*}
	Define the energy functional $\mathcal E:L^2(\Omega)\to[0,+\infty]$ by
	\begin{align*}
		\mathcal E(v)=
		\begin{cases}
			\displaystyle\frac1p\int_\Omega|Xv|^pdx,
			&\text{for }v\in\mathcal A\cap L^2(\Omega),\\[1mm]
			+\infty,&\text{otherwise}.
		\end{cases}
	\end{align*}
	Clearly, $\mathcal E$ is proper and convex, and
	\begin{align*}
		\overline{D(\mathcal E)}^{L^2(\Omega)}
		=\overline{\mathcal A\cap L^2(\Omega)}^{L^2(\Omega)}
		=L^2(\Omega),
	\end{align*}
	where $D(\mathcal E):=\{v\in L^2(\Omega):\mathcal E(v)<+\infty\}$ is the effective domain of $\mathcal E$.\ Moreover, for $v\in D(\mathcal E)$, denote $v_\Omega=|\Omega|^{-1}\int_\Omega vdx$.\ By using the horizontal Poincar\'e inequality and H\"older's inequality, we have
	\begin{align}\label{AE70}
		\|v\|_{L^p(\Omega)}
		&\leq\! \|v-v_\Omega\|_{L^p(\Omega)}
		+|\Omega|^{1/p}|v_\Omega|\leq\! C\|Xv\|_{L^p(\Omega)}
		+|\Omega|^{1/p-1/2}\|v\|_{L^2(\Omega)}.
	\end{align}
	Let $\{v_i\}_{i=1}^\infty\subset D(\mathcal E)$ and
	$v\in L^2(\Omega)$ satisfy
	\begin{align*}
		v_i\to v\quad\text{in }L^2(\Omega),
		\quad \sup_{i\geq1}\mathcal E(v_i)<\infty.
	\end{align*}
	It then follows from \eqref{AE70} that
	\begin{align*}
		\sup_{i\geq1}\|v_i\|_{HW^{1,p}(\Omega)}
		&\leq\! C\sup_{i\geq1}\big(
		\mathcal E(v_i)^{1/p}
		+\|v_i\|_{L^2(\Omega)}\big)<\infty.
	\end{align*}
	Up to a subsequence realizing the lower limit, this implies that
	\begin{align*}
		v_i&\rightharpoonup v
		\quad\text{in }HW^{1,p}(\Omega),\quad v\in\mathcal A,\\
		\mathcal E(v)
		&=\frac1p\int_\Omega|Xv|^p\,dx
		\leq\!\liminf_{i\to\infty}
		\frac1p\int_\Omega|Xv_i|^p\,dx
		=\liminf_{i\to\infty}\mathcal E(v_i).
	\end{align*}
	Thus $\mathcal E$ is lower semicontinuous on $L^2(\Omega)$. For $v\in D(\mathcal E)$ and $\xi\in L^2(\Omega)$, we have
	\begin{align*}
		\xi\in\partial\mathcal E(v)
		\;\,\Longleftrightarrow\;\,
		&\mathcal E(w)-\mathcal E(v)
		\geq\int_\Omega\xi(w-v)dx,
		\quad\text{for every }w\in D(\mathcal E)\\
		\;\,\Longleftrightarrow\;\,
		&\int_\Omega\xi\varphi dx
		=\int_\Omega A_p(Xv)\cdot X\varphi dx,
		\quad\text{for every }
		\varphi\in\mathcal V_{p}\cap L^2(\Omega),
	\end{align*}
	where $\partial\mathcal E(v)$ denotes the subdifferential of $\mathcal E$ at $v$ in $L^2(\Omega)$, $\mathcal{V}_{p}$ is given by \eqref{AE13}, the last equivalence follows from convexity and
	\begin{align*}
		\frac{d}{d\varepsilon}
		\mathcal E(v+\varepsilon\varphi)\Big|_{\varepsilon=0}
		=\int_\Omega A_p(Xv)\cdot X\varphi dx.
	\end{align*}
	Since
	\begin{align*}
		\phi\in\overline{D(\mathcal E)}^{L^2(\Omega)},
		\quad G\in L^2(0,T;L^2(\Omega)),
	\end{align*}
	it follows from \cite[Theorem~2.2]{AH2020} that
	\begin{align*}
		\begin{cases}
			\partial_tu_G+\partial\mathcal E(u_G)\ni G,
			&\text{for a.e. }t\in(0,T),\\
			u_G(\cdot,0)=\phi,
			&\text{in }L^2(\Omega)
		\end{cases}
	\end{align*}
	admits a unique solution satisfying
	\begin{align*}
		&u_G\in C([0,T];L^2(\Omega))
		\cap W_{\mathrm{loc}}^{1,2}((0,T];L^2(\Omega)),\\
		&\int_0^T\mathcal E(u_G(\cdot,t))dt
		=\frac1p\int_{\Omega_T}|Xu_G|^pdxdt<\infty.
	\end{align*}
	In particular, for a.e.\ $t\in(0,T)$, we have
	\begin{align*}
		\int_\Omega\partial_tu_G\varphi dx
		+\int_\Omega A_p(Xu_G)\cdot X\varphi dx
		=\int_\Omega G\varphi dx,
	\end{align*}
for every $\varphi\in\mathcal V_{p}\cap L^2(\Omega)$.\ Hence $u_G$ is an energy solution of the prescribed-source problem.
	
For $G,H\in L^\infty(\Omega_T)$, let $z=u_G-u_H$.\ Then $z$ satisfies
	\begin{align*}
		\begin{cases}
			\partial_tz-\Div(A_p(Xu_G)-A_p(Xu_H))
			=G-H,
			&\text{in }\Omega_T,\\[1pt]
			z=0\;\,\text{or}\;\,
			(A_p(Xu_G)-A_p(Xu_H))\cdot\nu_H=0,
			&\text{on }\partial\Omega\times(0,T),\\[1pt]
			z(\cdot,0)=0,
			&\text{in }\Omega.
		\end{cases}
	\end{align*}
	Testing the difference equation with $z$ via Steklov averaging, we obtain from \eqref{AQ09} that for every $t\in[0,T]$,
	\begin{equation}\label{AQ35}
		\begin{aligned}
			&\frac12\|z(\cdot,t)\|_{L^2(\Omega)}^2
			+c_p\int_0^t\!\int_\Omega
			|V(Xu_G)-V(Xu_H)|^2dxd\tau\\
			&\leq\!\frac12\|z(\cdot,t)\|_{L^2(\Omega)}^2+\int_0^t\!\int_\Omega
			\big(A_p(Xu_G)-A_p(Xu_H)\big)
			\cdot(Xu_G-Xu_H)dxd\tau\\
			&=\int_0^t\!\int_\Omega(G-H)zdxd\tau,
		\end{aligned}
	\end{equation}
	where $c_p=4(p-1)/p^2$.\ In particular, taking $G=H$, we have $u_G=u_H$, which proves uniqueness in the energy class.	
	
	\noindent{\bf Step 2.}\ We next construct bounded approximate solutions by truncating the lower-order term and applying Schauder's fixed point theorem.\ For $N\in\mathbb N$, let
	\begin{align*}
		T_N(z)=\max\{-N,\min\{z,N\}\},\quad
		\mathcal K_N=\big\{G\in L^2(\Omega_T):
		|G|\leq N\ \text{a.e.~in }\Omega_T\big\}.
	\end{align*}
	Clearly, $\mathcal K_N$ is a nonempty, bounded, closed and convex subset of $L^2(\Omega_T)$. For each $G\in\mathcal K_N$, let $u_G$ be the unique energy solution obtained in Step~1 and define
	\begin{align*}
		S_N(G)=T_N\big(b(x,t,u_G,Xu_G)\big).
	\end{align*}
	Since $|S_N(G)|\leq\! N$ a.e. in $\Omega_T$, we have $S_N(\mathcal K_N)\subseteq\mathcal K_N$.\ We first show that $S_N$ is continuous.\ For $G,H\in\mathcal K_N$, it follows from \eqref{AQ35}
	and H\"older's inequality that
	\begin{align*}
		&\frac12\|u_G(\cdot,t)-u_H(\cdot,t)\|_{L^2(\Omega)}^2+c_p\int_0^t\!\int_\Omega
		|V(Xu_G)-V(Xu_H)|^2dxd\tau\\
		&\leq\!\int_0^t\|G(\cdot,\tau)-H(\cdot,\tau)\|_{L^2(\Omega)}\|u_G(\cdot,\tau)-u_H(\cdot,\tau)\|_{L^2(\Omega)}d\tau\\
		&\leq\! T^{1/2}\|G-H\|_{L^2(\Omega_T)}\|u_G-u_H\|_{C([0,T];L^2(\Omega))},
	\end{align*}
	which implies that
	\begin{align}\label{AE63}
		\begin{cases}	
			\|u_G-u_H\|_{C([0,T];L^2(\Omega))}\leq\! 2T^{1/2}\|G-H\|_{L^2(\Omega_T)},\\[1mm]
			\|V(Xu_G)-V(Xu_H)\|_{L^2(\Omega_T)}^2\leq\!2Tc_p^{-1}\|G-H\|_{L^2(\Omega_T)}^2.
		\end{cases}	
	\end{align}
	Let $\{G_i\}_{i=1}^\infty\subset\mathcal K_N$ and $G\in\mathcal K_N$ satisfy that $G_i\longrightarrow G$ in $L^2(\Omega_T)$, as $i\rightarrow\infty$.\ Then we have from \eqref{AE63} that
	\begin{align*}
		u_{G_i}\longrightarrow u_G
		\quad\text{in }C([0,T];L^2(\Omega)),\quad V(Xu_{G_i})\longrightarrow V(Xu_G)
		\quad\text{in }L^2(\Omega_T;\mathbb R^{2n}).
	\end{align*}
	Therefore, every subsequence of $\{G_i\}$ admits a further subsequence, denoted by $\{G_{i_j}\}$, such that
	\begin{align*}
		u_{G_{i_j}}\longrightarrow u_G,\quad V(Xu_{G_{i_j}})\longrightarrow V(Xu_G) \quad\text{a.e.~in }\Omega_T,\quad\text{as }j\rightarrow\infty.
	\end{align*}
	By the continuity of $V^{-1}$ on $\mathbb R^{2n}$, where
	\begin{align*}
		V^{-1}(Y)=|Y|^{2/p-1}Y\;\,(Y\neq0),
		\quad V^{-1}(0)=0,
	\end{align*}
	we have
	\begin{align*}
		Xu_{G_{i_j}}=V^{-1}\big(V(Xu_{G_{i_j}})\big)\longrightarrow V^{-1}\big(V(Xu_G)\big)=Xu_G,\quad\text{a.e.~in }\Omega_T,\quad\text{as }j\rightarrow\infty.
	\end{align*}
	Since $b(x,t,\cdot,\cdot)$ is continuous on $\mathbb R\times\mathbb R^{2n}$ for a.e.~$(x,t)\in\Omega_T$ and $T_N$ is continuous on $\mathbb R$, it follows that when $j\rightarrow\infty,$
	\begin{align*}
		S_N(G_{i_j})=T_N\big(b(x,t,u_{G_{i_j}},Xu_{G_{i_j}})\big)\longrightarrow T_N\big(b(x,t,u_G,Xu_G)\big)=S_N(G),\quad\text{in }\Omega_T.
	\end{align*}
	Moreover, due to the fact that
	\begin{align*}
		|S_N(G_{i_j})-S_N(G)|^2\leq\!\big(|S_N(G_{i_j})|+|S_N(G)|\big)^2\leq\! 4N^2\in L^1(\Omega_T),
	\end{align*}
	we deduce from the dominated convergence theorem that
	\begin{align*}
		\lim_{j\to\infty}\|S_N(G_{i_j})-S_N(G)\|_{L^2(\Omega_T)}^2=\int_{\Omega_T}\lim_{j\to\infty}
		|S_N(G_{i_j})-S_N(G)|^2dxdt=0.
	\end{align*}
	By the arbitrariness of the initial subsequence, we obtain
	\begin{align*}
		S_N(G_i)\longrightarrow S_N(G)
		\quad\text{in }L^2(\Omega_T),\quad\text{as }i\rightarrow\infty.
	\end{align*}
	Thus $S_N$ is continuous.
	
	We next show that $S_N$ is compact.\ Let $\{G_i\}_{i=1}^\infty$ be an arbitrary sequence in $\mathcal K_N$. Based on the fact that
	\begin{align*}
		|G_i|\leq N\leq N+L|Xu_{G_i}|^{p/2},
		\quad
		\|N\|_{L^s(0,T;L^q(\Omega))}
		=NT^{1/s}|\Omega|^{1/q},
	\end{align*}
	it follows from the global boundedness in \eqref{AQ11} and interior H\"older estimates in \eqref{AQ08} that for every $x,y\in K\Subset\Omega$ and $t,\tilde t\in[\delta,T]$, 
	\begin{align}\label{AE71}
		\sup_{i\geq1}\|u_{G_i}\|_{L^\infty(\Omega_T)}
		\leq\! C_{1},\quad |u_{G_i}(x,t)-u_{G_i}(y,\tilde t)|\leq\! C_{2}\big(d_H(x,y)^\alpha+|t-\tilde t|^\beta\big),
	\end{align}
	where $C_{1}=C_{1}(N)$ and $C_{2}=C_{2}(N,\operatorname{dist}_H(K,\partial\Omega),\delta)$.\ Choose a sequence of compact sets $\{K_m\}_{m=1}^\infty$ such that
	\begin{align*}
		K_m\subseteq K_{m+1}\Subset\Omega,\quad \bigcup_{m=1}^\infty K_m=\Omega.
	\end{align*}
	It then follows from \eqref{AE71} that $\{u_{G_i}\}_{i=1}^\infty$ is uniformly bounded and equicontinuous on $K_m\times[T/(m+1),T]$. In light of
	\begin{align*}
		\bigcup_{m=1}^\infty
		K_m\times[T/(m+1),T]=\Omega\times(0,T],
	\end{align*}
	the Arzel\`a--Ascoli theorem and a diagonal argument yield a subsequence, still denoted by $\{u_{G_i}\}$, and a function $v\in C(\Omega\times(0,T])$ such that when $i\rightarrow\infty,$
	\begin{align*}
		u_{G_i}\longrightarrow v
		\quad\text{uniformly on }K_m\times[T/(m+1),T],
		\quad\text{for every }m\geq1.
	\end{align*}
	In particular,
	\begin{align*}
		u_{G_i}\longrightarrow v,\quad |u_{G_i}-v|\leq\! 2C_1,\quad\text{a.e.~in }\Omega_T.
	\end{align*}
	Then we obtain from the dominated convergence theorem that
	\begin{align*}
		\lim_{i\to\infty}\|u_{G_i}-v\|_{L^1(\Omega_T)}=0.
	\end{align*}
	Applying \eqref{AQ35} with $G=G_i$, $H=G_j$ and $t=T$, we obtain
	\begin{align*}
		&c_p\|V(Xu_{G_i})-V(Xu_{G_j})\|_{L^2(\Omega_T)}^2\leq\!\int_{\Omega_T}|G_i-G_j||u_{G_i}-u_{G_j}|dxdt\notag\\
		&\leq\!2N\|u_{G_i}-u_{G_j}\|_{L^1(\Omega_T)}\leq\!2N\big(
		\|u_{G_i}-v\|_{L^1(\Omega_T)}
		+\|u_{G_j}-v\|_{L^1(\Omega_T)}\big)
		\longrightarrow0,
	\end{align*}
as $i,j\to\infty.$ Hence there exists $Y\in L^2(\Omega_T;\mathbb R^{2n})$ such that, up to a further subsequence,
	\begin{align*}
		V(Xu_{G_i})\longrightarrow Y,
		\quad\text{in }L^2(\Omega_T;\mathbb R^{2n})
		\text{ and a.e.~in }\Omega_T,
	\end{align*}
	and
	\begin{align*}	
		Xu_{G_i}=V^{-1}\big(V(Xu_{G_i})\big)
		\longrightarrow V^{-1}(Y),
		\quad\text{a.e.~in }\Omega_T,
	\end{align*}
	as $i\rightarrow\infty.$\ Consequently, we have
	\begin{align*}
		S_N(G_i)=T_N\big(b(x,t,u_{G_i},Xu_{G_i})\big)\longrightarrow T_N\big(b(x,t,v,V^{-1}(Y))\big),
		\quad\text{a.e.~in }\Omega_T.
	\end{align*}
	Combining this and the fact of $|S_N(G_i)-T_N(b(x,t,v,V^{-1}(Y)))|^2\leq\! 4N^2$, we deduce from the dominated convergence theorem that
	\begin{align*}
		S_N(G_i)\longrightarrow T_N\big(b(x,t,v,V^{-1}(Y))\big),\quad\text{in }L^2(\Omega_T),\quad\text{as }i\rightarrow\infty.
	\end{align*}
	Thus $S_N(\mathcal K_N)$ is relatively compact in $L^2(\Omega_T)$.\ Therefore, it follows from Schauder's fixed point theorem that there exists
	$F_N\in\mathcal K_N$ such that
	\begin{align*}
		F_N=S_N(F_N)=T_N\big(b(x,t,u_{F_N},Xu_{F_N})\big).
	\end{align*}
	Setting $u_N:=u_{F_N}$, we obtain
	\begin{align*}
		\begin{cases}
			\partial_tu_N-\Div\! A_p(Xu_N)
			=T_N\big(b(x,t,u_N,Xu_N)\big),
			&\text{in }\Omega_T,\\[1pt]
			u_N=g\;\,\text{or}\;\,
			A_p(Xu_N)\cdot\nu_H=0,
			&\text{on }\partial\Omega\times(0,T),\\[1pt]
			u_N(\cdot,0)=\phi,
			&\text{in }\Omega.
		\end{cases}
	\end{align*}
	Moreover, by \eqref{AQ03}, we have
	\begin{align}\label{AE72}
		|F_N|=\big|T_N\big(b(x,t,u_N,Xu_N)\big)\big|\leq\!|b(x,t,u_N,Xu_N)|\leq\!\psi+L|Xu_N|^{p/2}.
	\end{align}	
	
	\noindent{\bf Step 3.}\ We next establish the uniform integrability of $\{F_N\}_{N=1}^\infty$ by deriving an $L^p$ estimate for $Xu_N$ independent of $N$. In view of \eqref{AE72}, it follows from Theorem \ref{lem:global-bound} that
	\begin{align}\label{AE73}
		\sup_{N\geq1}\|u_N\|_{L^\infty(\Omega_T)}
		\leq\! C.
	\end{align}
	In the following calculations, we take $g=0$ in the Neumann case.\ Testing the equation for $u_N$ with $u_N-g$ via Steklov averaging, we deduce that for $t\in[0,T]$,
	\begin{align*}
		&\frac12\|u_N(\cdot,t)-g\|_{L^2(\Omega)}^2
		+\int_0^t\!\int_\Omega|Xu_N|^pdxd\tau\\
		&=\frac12\|\phi-g\|_{L^2(\Omega)}^2+\int_0^t\!\int_\Omega A_p(Xu_N)\cdot Xg dxd\tau+\int_0^t\!\int_\Omega F_N(u_N-g)dxd\tau\\
		&\leq\!\frac12\|\phi-g\|_{L^2(\Omega)}^2+\int_0^t\!\int_\Omega\big( |Xu_N|^{p-1}|Xg|+
		\big(\psi+L|Xu_N|^{p/2}\big)|u_N-g|\big)dxd\tau,
	\end{align*}
	which, together with \eqref{AE73} and Young's inequality, shows that
	\begin{align*}
		&\frac12\|u_N(\cdot,t)-g\|_{L^2(\Omega)}^2
		+\frac12\int_0^t\!\int_\Omega|Xu_N|^pdxd\tau\\
		&\leq\!\frac12\|\phi-g\|_{L^2(\Omega)}^2
		+CT\|Xg\|_{L^p(\Omega)}^p
		+C\|\psi\|_{L^1(\Omega_T)}+C|\Omega_T|.
	\end{align*}
	This indicates that
	\begin{align}\label{AE75}
		\sup_{N\geq1}\int_{\Omega_T}|Xu_N|^pdxdt
		\leq\! C.
	\end{align}
	Set $r:=\min\{s,q,2\}>1$.\ Using H\"older's inequality and \eqref{AE75}, it follows that
	\begin{align}\label{AE76}
		\|F_N\|_{L^r(\Omega_T)}
		&\leq\!\|\psi\|_{L^r(\Omega_T)}
		+L\big\||Xu_N|^{p/2}\big\|_{L^r(\Omega_T)}\notag\\
		&\leq\! T^{\frac1r-\frac1s}
		|\Omega|^{\frac1r-\frac1q}\mathcal Q_2+L|\Omega_T|^{\frac1r-\frac12}
		\bigg(\int_{\Omega_T}|Xu_N|^pdxdt\bigg)^{1/2}\leq\! C,
	\end{align}
	where $C$ is independent of $N$.\ Hence, for every measurable set $E\subset\Omega_T$, we have
	\begin{align}\label{AE80}
		\sup_{N\geq1}\int_E|F_N|dxdt
		\leq\! |E|^{1-1/r}
		\sup_{N\geq1}\|F_N\|_{L^r(\Omega_T)}
		\leq\! C|E|^{1-1/r}
		\longrightarrow0,
	\end{align}
as $|E|\to0.$ Therefore, $\{F_N\}_{N=1}^\infty$ is uniformly integrable in $\Omega_T$.	
	
	\noindent{\bf Step 4.}\ We now establish the strong convergence of the approximate solutions and pass to the limit in the weak formulation.\ Based on \eqref{AE72}, we obtain that the interior H\"older estimate in \eqref{AQ08} for $u_{N}$ is uniform in $N$.\ Arguing as in Step~2, by the Arzel\`a--Ascoli
	theorem and a diagonal argument, there exist a subsequence,
	still denoted by $\{u_N\}$, and a function
	$u\in C(\Omega\times(0,T])$ such that
	\begin{align*}
		u_N\longrightarrow u
		\quad\text{locally uniformly in }\Omega\times(0,T],\quad u_N\longrightarrow u
		\quad\text{a.e.~in }\Omega_T,\quad\text{as }N\rightarrow\infty.
	\end{align*}
	By \eqref{AE73}, we obtain
	\begin{align*}
		\sup_{N\geq1}\|u_N\|_{L^\infty(\Omega_T)}
		+\|u\|_{L^\infty(\Omega_T)}
		\leq\! C.
	\end{align*}
	Hence, by the dominated convergence theorem, it follows that for every
	$1\leq l<\infty$,
	\begin{align}\label{AE78}
		\lim_{N\to\infty}\|u_N-u\|_{L^l(\Omega_T)}^l
		=\int_{\Omega_T}\lim_{N\to\infty}|u_N-u|^ldxdt=0.
	\end{align}
	Recall that $r=\min\{s,q,2\}>1$ and $r'=r/(r-1)$.\ A consequence of \eqref{AE76}, \eqref{AE78} and H\"older's inequality gives that
	\begin{align*}
		&\int_{\Omega_T}|F_N-F_J||u_N-u_J|dxdt\leq\!\big(
		\|F_N\|_{L^r(\Omega_T)}
		+\|F_J\|_{L^r(\Omega_T)}\big)
		\|u_N-u_J\|_{L^{r'}(\Omega_T)}\\
		&\leq\! C\big(
		\|u_N-u\|_{L^{r'}(\Omega_T)}
		+\|u_J-u\|_{L^{r'}(\Omega_T)}\big)
		\longrightarrow0,\quad \text{as }N,J\to\infty.
	\end{align*}
	Applying \eqref{AQ35} with $G=F_N$ and $H=F_J$, we obtain
	\begin{align*}
		&\frac12\|u_N-u_J\|_{C([0,T];L^2(\Omega))}^2+c_p\int_{\Omega_T}
		|V(Xu_N)-V(Xu_J)|^2dxdt\\
		&\leq\!2\int_{\Omega_T}|F_N-F_J||u_N-u_J|dxdt
		\longrightarrow0,\quad \text{as }N,J\to\infty.
	\end{align*}
	Consequently, $\{u_N\}$ and $\{V(Xu_N)\}$ are Cauchy sequences in $C([0,T];L^2(\Omega))$ and $L^2(\Omega_T;\mathbb R^{2n})$, respectively. Then there exists $Y\in L^2(\Omega_T;\mathbb R^{2n})$ such that
	\begin{align}\label{AE79}
		u_N\longrightarrow u
		\quad\text{in }C([0,T];L^2(\Omega)),\quad V(Xu_N)\longrightarrow Y
		\quad\text{in }L^2(\Omega_T;\mathbb R^{2n}),
	\end{align}
	as $N\rightarrow\infty.$ Passing to a further subsequence, still denoted by $\{u_N\}$, and using the continuity of $V^{-1}$, we have
	\begin{align*}
		V(Xu_N)\longrightarrow Y
		\quad\text{a.e.~in }\Omega_T,\;\,\text{and}\;\, Xu_N=V^{-1}\big(V(Xu_N)\big)
		\longrightarrow V^{-1}(Y)\quad\text{a.e.~in }\Omega_T,
	\end{align*}
	as $N\rightarrow\infty.$ From \eqref{AE79}, we obtain
	\begin{align*}
		&\int_{\Omega_T}
		\big||Xu_N|^p-|Y|^2\big|dxdt=\int_{\Omega_T}
		\big||V(Xu_N)|^2-|Y|^2\big|dxdt\\
		&\leq\!\big(
		\|V(Xu_N)\|_{L^2(\Omega_T)}
		+\|Y\|_{L^2(\Omega_T)}\big)
		\|V(Xu_N)-Y\|_{L^2(\Omega_T)}
		\longrightarrow0,\quad \text{as }N\rightarrow\infty.
	\end{align*}
	Thus $\{|Xu_N|^p\}$ is uniformly integrable in $\Omega_T$. Note that
	\begin{align*}
		|Xu_N-V^{-1}(Y)|^p\leq\! 2^{p-1}\big(|Xu_N|^p+|V^{-1}(Y)|^p\big)=\!2^{p-1}\big(|Xu_N|^p+|Y|^2\big).
	\end{align*}
	It then follows from Vitali's convergence theorem that
	\begin{align*}
		Xu_N\longrightarrow V^{-1}(Y),\quad\text{in }L^p(\Omega_T;\mathbb R^{2n}),\quad\text{as }N\rightarrow\infty.
	\end{align*}
	This, combined with \eqref{AE79}, gives that for every $\varphi\in C_0^\infty(\Omega_T;\mathbb R^{2n})$,
	\begin{align*}
		&\int_{\Omega_T}V^{-1}(Y)\cdot\varphi dxdt=\lim_{N\to\infty}
		\int_{\Omega_T}Xu_N\cdot\varphi dxdt\\
		&=-\lim_{N\to\infty}
		\int_{\Omega_T}u_N\Div\varphi dxdt=-\int_{\Omega_T}u\Div\varphi dxdt,
	\end{align*}
	which reads that
	\begin{align*}
		Xu=V^{-1}(Y),\quad Y=V(Xu)
		\quad\text{a.e.~in }\Omega_T.
	\end{align*}
	In particular, when $N\rightarrow\infty,$
	\begin{align*}
		u_N\longrightarrow u
		\quad\text{in }L^p(0,T;HW^{1,p}(\Omega)),\quad
		Xu_N\longrightarrow Xu
		\quad\text{in }L^p(\Omega_T;\mathbb R^{2n}).
	\end{align*}
	By the continuity of $A_p$, we have
	\begin{align*}
		A_p(Xu_N)\to A_p(Xu)
		\quad\text{a.e.~in }\Omega_T,\quad \text{as }N\rightarrow\infty.
	\end{align*}
	Observe that
	\begin{align*}
		&|A_p(Xu_N)-A_p(Xu)|^{p'}\notag\\
		&\leq\! 2^{p'-1}\big(|A_p(Xu_N)|^{p'}+|A_p(Xu)|^{p'}\big)=2^{p'-1}\big(|Xu_N|^p+|Xu|^p\big).
	\end{align*}
	Then a consequence of Vitali's convergence theorem shows that
	\begin{align*}
		A_p(Xu_N)\longrightarrow A_p(Xu)
		\quad\text{in }L^{p'}(\Omega_T;\mathbb R^{2n}),\quad\text{as }N\rightarrow\infty.
	\end{align*}
	
	On the other hand, since the mapping $(z,P)\mapsto b(x,t,z,P)$ is continuous for a.e.\ $(x,t)\in\Omega_T$, we have
	\begin{align*}
		b(x,t,u_N,Xu_N)\longrightarrow b(x,t,u,Xu)
		\quad\text{a.e.~in }\Omega_T,\quad\text{as }N\rightarrow\infty,
	\end{align*}
	which, in combination with the fact that $T_N$ is $1$-Lipschitz, leads to that
	\begin{align*}
		&|F_N-b(x,t,u,Xu)|\\
		&\leq\!\big|T_N(b(x,t,u_N,Xu_N))
		-T_N(b(x,t,u,Xu))\big|+\big|T_N(b(x,t,u,Xu))-b(x,t,u,Xu)\big|\\
		&\leq\!|b(x,t,u_N,Xu_N)-b(x,t,u,Xu)|+\big(|b(x,t,u,Xu)|-N\big)_+
		\longrightarrow0
		\quad\text{a.e.~in }\Omega_T,
	\end{align*}
	as $N\rightarrow\infty.$ By the uniform integrability of $\{F_N\}$ established in \eqref{AE80}, it follows from Vitali's convergence theorem again that
	\begin{align*}
		F_N\longrightarrow b(x,t,u,Xu)
		\quad\text{in }L^1(\Omega_T),\quad\text{as }N\rightarrow\infty.
	\end{align*}
	
	Finally, for every $\varphi\in L^p(0,T;\mathcal V_{p}) \cap W^{1,2}(0,T;L^2(\Omega))\cap L^\infty(\Omega_T)$ with $\varphi(\cdot,T)=0$, the weak formulation for $u_N$ reads that
	\begin{align*}
		&-\int_{\Omega_T}u_N\partial_t\varphi dxdt+\int_{\Omega_T}A_p(Xu_N)\cdot X\varphi dxdt=\int_{\Omega_T}F_N\varphi dxdt
		+\int_\Omega\phi(x)\varphi(x,0)dx.
	\end{align*}
	Observe that when $N\rightarrow\infty,$
	\begin{align*}
		&\bigg|\int_{\Omega_T}
		(u_N-u)\partial_t\varphi dxdt\bigg|\leq\!\|u_N-u\|_{L^2(\Omega_T)}
		\|\partial_t\varphi\|_{L^2(\Omega_T)}
		\longrightarrow0,\\
		&\bigg|\int_{\Omega_T}
		\big(A_p(Xu_N)-A_p(Xu)\big)\cdot X\varphi dxdt\bigg|\notag\\
		&\leq\!\|A_p(Xu_N)-A_p(Xu)\|_{L^{p'}(\Omega_T)}
		\|X\varphi\|_{L^p(\Omega_T)}
		\longrightarrow0,\\
		&\bigg|\int_{\Omega_T}
		\big(F_N-b(x,t,u,Xu)\big)\varphi dxdt\bigg|\leq\!\|F_N-b(x,t,u,Xu)\|_{L^1(\Omega_T)}
		\|\varphi\|_{L^\infty(\Omega_T)}
		\longrightarrow0.
	\end{align*}
	Passing to the limit as $N\to\infty$, we conclude that
	\begin{align*}
		&-\int_{\Omega_T}u\partial_t\varphi dxdt
		+\int_{\Omega_T}A_p(Xu)\cdot X\varphi dxdt\notag\\
		&=\int_{\Omega_T}b(x,t,u,Xu)\varphi dxdt+\int_\Omega\phi(x)\varphi(x,0) dx.
	\end{align*}
	Moreover, we have
	\begin{align*}
		\|u(\cdot,0)-\phi\|_{L^2(\Omega)}=\|u(\cdot,0)-u_N(\cdot,0)\|_{L^2(\Omega)}\leq\!\|u-u_N\|_{C([0,T];L^2(\Omega))}
		\longrightarrow0,
	\end{align*}
as $N\rightarrow\infty.$ The proof is complete.
	
\end{proof}

%
%%
%\noindent{\bf{\large Conflict of interest.}}\ The authors declare that they have no conflict of interest.
%\noindent{\bf{\large Data Availability Statement.}}\ No datasets are associated with this article.

\noindent{\bf{\large Declaration of Generative AI Use.}}\ The author used ChatGPT to assist with counterexample construction, estimate derivation, and language editing.
%The author has reviewed the terms of use of the AI tool and take full responsibility for the originality, accuracy, and integrity of the manuscript.

\noindent{\bf{\large Acknowledgements.}} Z. Zhao was partially supported by NSFC (No.\ 12501254).

%\noindent{\bf{\large Statements.}}

%\noindent{\bf{\large Acknowledgements.}}

\end{document}